\documentclass[11pt,reqno,oneside,a4paper]{amsart}
\usepackage[T1]{fontenc}
\usepackage{lmodern,amsmath,amssymb}
\usepackage{microtype}
\usepackage[left=37mm,right=37mm,top=38mm,bottom=38mm,headsep=10pt]{geometry}
\usepackage{tikz,float}
\usepackage[unicode,colorlinks=true,linkcolor=black,citecolor=black]{hyperref}
\definecolor{inklink}{rgb}{0.13,0.25,0.33}
\hypersetup{urlcolor=inklink,
  pdftitle={On the volume of flexible polyhedra in even-dimensional hyperbolic space},
  pdfauthor={Shengyu Li},
  pdfsubject={Oriented volume of bounded flexible hyperbolic polyhedra},
  pdfkeywords={flexible polyhedra, hyperbolic volume, Bellows conjecture, lattice trees}}
\ifdefined\pdfgentounicode
  \input glyphtounicode
\fi
\numberwithin{equation}{section}
\newtheorem{theorem}{Theorem}[section]
\newtheorem{proposition}[theorem]{Proposition}
\newtheorem{lemma}[theorem]{Lemma}
\newtheorem{corollary}[theorem]{Corollary}
\newcommand{\HH}{\mathbb H}
\newcommand{\RR}{\mathbb R}
\newcommand{\CC}{\mathbb C}
\newcommand{\QQ}{\mathbb Q}
\newcommand{\OO}{\mathcal O}
\DeclareMathOperator{\ord}{ord}
\newcommand{\dd}{\mathrm d}
\newcommand{\ii}{\mathrm i}
\newcommand{\refpaper}[2]{\href{#1}{\emph{#2}}}
\title[Volume of flexible hyperbolic polyhedra]{On the volume of flexible polyhedra\\
  in even-dimensional hyperbolic space}
\author[Shengyu Li]{Shengyu Li}
\address[Shengyu Li]{School of Mathematics and Statistics, and Hunan Provincial University Key Laboratory for Big Data Analysis and Application, Hunan First Normal University, Changsha 410205, Hunan, P. R. China.}
\email{lishengyu@hnu.edu.cn}

\date{}

\begin{document}
\begin{abstract}
Let \(n\ge4\) be even. We prove that every continuous flex
of a bounded, closed, oriented simplicial polyhedron in \(\HH^n\)
with fixed edge lengths preserves its generalized oriented volume.
The edges may be arbitrarily long, and the faces may be degenerate.
For nondegenerate facets the Schl\"afli formula reduces the problem
to the vanishing of a weighted sum of orders of dihedral phases
on a smooth projective curve. We regroup this sum by lattice edges.
At each edge the corresponding ridges form a cycle whose components
have zero signed volume in \(\HH^{n-2}\). A fixed pairing of
subdivided faces reduces the general case to this one.
\end{abstract}
\setbox\abstractbox=\vtop{%
  \unvbox\abstractbox
  \bigskip
  {\normalfont\Small\leftskip=3pc \rightskip=3pc
   \noindent\textit{2020 Mathematics Subject Classification.}\enspace
   Primary 52C25, Secondary 51M10, 51M25.\par}}
\maketitle

\section{Introduction}\label{sec:intro}
Can a polyhedron change its volume as its faces turn rigidly
about their common ridges? In Euclidean three-space Sabitov
proved that the volume satisfies a polynomial determined by
the edge lengths \cite{sab}. Gaifullin extended this result
to higher Euclidean dimensions \cite{eucl}. In hyperbolic space
he proved volume invariance in odd dimensions \cite{odd}
and for short enough edges in every dimension \(n\ge3\)~\cite{small}.

In Gaifullin's proof the Schl\"afli formula shows that the
difference between two branches of the volume is real. In odd
dimensions his continuation theorem for simplex volumes shows
that this difference is also purely imaginary, hence zero.
In even dimensions the continuation theorem gives only the
reality of the difference \cite[Remark~1.4]{odd}.
We prove a geometric cancellation among the ridges that imposes
no upper bound on the edge lengths. In \(\HH^4\) it is an
equality between sums of triangle areas.

Our proof for even \(n\ge4\) also works in odd dimensions, so
we state the theorem for all \(n\ge3\). We write \(V(P)\)
for the generalized oriented volume in curvature \(-1\), defined
by a cone integral in Section~\ref{sec:arcs}.

\begin{samepage}
\begin{theorem}\label{thm:main}
Let \(n\ge3\) and let \(K\) be a finite, closed, oriented simplicial
\((n-1)\)-pseudomanifold. If \(P_t:|K|\to\HH^n\) is a continuous
flex with finite vertices and fixed labeled edge lengths, then
\(V(P_t)\) is independent of \(t\), including when some faces are
degenerate.
\end{theorem}
\end{samepage}

In a closed simplicial \((n-1)\)-pseudomanifold every simplex
lies in an \((n-1)\)-simplex, called a facet. Each
\((n-2)\)-simplex, or ridge, belongs to exactly two facets.
The facets are connected by ridge adjacency and induce opposite
orientations on every common ridge, so their sum \([K]\) is a cycle.

A realization assigns a point of \(\HH^n\) to each vertex and
straightens each simplex geodesically. We allow self-intersections.
For an embedded boundary with its outward orientation, \(V\)
is the usual enclosed volume. In particular, an embedded
polyhedral boundary with rigid faces in \(\HH^{2k}\), \(k\ge2\),
encloses constant volume during a flex through embeddings.
The assertion for several components follows by additivity.

Signed relations among ridge volumes already occur in special
families. For a flexible
cross-polytope of the simplest type in \(\HH^4\), Gaifullin found
four signed area relations, each involving eight triangular
ridges \cite{cross}. In dimension three, Slutskiy obtained a
signed relation among the equatorial edge lengths of a hyperbolic
suspension \cite{slut}. Gallet, Grasegger, Legersk\'y and Schicho
found cycles with signed edge-length sum zero in flexible
Euclidean polyhedra \cite{ggls}. For a hyperbolic flex with nondegenerate facets we obtain a
relation at each point of an algebraic parameter curve. One point
recovers all eight coefficients in a relation of Gaifullin, up to
the common orientation factor computed in Section~\ref{sec:real}.

Suppose for now that the facets are nondegenerate. For each
ridge \(F\), let \(a_F\) be its unsigned \((n-2)\)-volume and
\(\alpha_F\) its oriented dihedral angle modulo \(2\pi\).
We use the phase \(q_F=\exp(\ii\alpha_F)\) to keep track of the
angle without choosing a global lift. Gaifullin's version of the
Schl\"afli formula applies to differentiable families of bounded
oriented hyperbolic polyhedra with nondegenerate faces, including
self-intersecting realizations \cite[Lemma~9.1]{odd}. It uses
the unsigned ridge volumes and the differentials of local real
lifts of the angles. Two lifts differ locally by a constant in
\(2\pi\mathbb Z\). With the edge lengths fixed, the \(a_F\)
are constant and \(\dd q_F/q_F=\ii\,\dd\alpha_F\), so
\begin{equation}
 -(n-1)\,\dd V=\sum_F a_F\,\dd\alpha_F,\qquad
 \sum_F a_F\,\frac{\dd q_F}{q_F}=-(n-1)\ii\,\dd V .
 \label{eq:sch}
\end{equation}
We can join any two configurations of the flex by finitely
many algebraic arcs. On each arc the phases extend to meromorphic
functions on a smooth projective curve \(\mathcal C\). We prove
the identity
\begin{equation}
       \sum_F a_F\,\ord_p(q_F)=0
       \qquad\text{for every }p\in\mathcal C .
 \label{eq:pointwise}
\end{equation}
A zero contributes a positive order and a pole a negative one.
The cancellation in \eqref{eq:pointwise} is among ridges at the
same point \(p\). Thus the vector of ridge
volumes lies in the kernel of the integer matrix of orders.
This kernel has a basis of integral vectors. Each defines a
product of powers of the phases that has no zeros or poles
and is therefore constant on the projective curve. Taking logarithmic
differentials gives the vanishing of \(\dd V\) in \eqref{eq:sch},
as Lemma~\ref{lem:dlog} makes precise.

To prove the cancellation, we associate a lattice to each facet
at \(p\). The two lattices at a ridge \(F\) are joined by a
path of length \(\lvert\ord_p(q_F)\rvert\). Fix a lattice edge
and take all the ridges whose paths cross it, giving each ridge
the sign of its crossing. They form a cycle. We prove this
in Section~\ref{sec:paths} by computing its boundary at each
\((n-3)\)-face in a local tree.

A second sign recovers the sign of the order from the crossing
direction. In Section~\ref{sec:real} we realize each component
of the cycle in a copy of \(\HH^{n-2}\), taking adjacency along
codimension-one faces. The second sign is precisely the
orientation of the realized ridge. Since the hyperbolic volume
form is exact, the signed volume of each component vanishes.
Summing over all lattice edges gives \eqref{eq:pointwise}.

Exactness is essential here. On a sphere a top-dimensional
cycle can have nonzero degree, a distinction relevant to
Gaifullin's spherical counterexamples and his discussion of
possible failure in even-dimensional hyperbolic space
\cite{exotic}.

For the cross-polytope the four relations arise at the points
\(u=\ii/\lambda_k\) determined by the positive parameters
\(\lambda_k\). We compute the orders in Section~\ref{sec:real}
and identify the reduced planes in Appendix~\ref{app:cross}.
In the four-triangle example of Appendix~\ref{app:hinge} the
signs can be read directly from a planar subdivision.

Finally, a collapsed facet has zero volume contribution but
may still be needed to cancel a boundary. In
Section~\ref{sec:finish}, Lemma~\ref{lem:subchain} preserves
this cancellation under subdivision and Lemma~\ref{lem:pairing}
gives a pairing valid throughout the flex. For nondegenerate
facets the order identity also proves constancy of the Dehn
invariant on each component of the realization space, as we
show in Corollary~\ref{cor:dehn}.

\section{Dihedral phases on an algebraic flex}\label{sec:arcs}
To compare two configurations of a continuous flex, we shall
join them by a path made up of finitely many algebraic arcs.
Along each arc the dihedral phases are meromorphic on a common
curve. The edge lengths keep the face dimensions fixed along
the new path, and continuity of volume will allow us to pass
from one arc to the next.

Take \(g(x,y)=-x_0y_0+\sum_{j=1}^n x_jy_j\) and let \(\Delta\)
denote the coordinate determinant. We work on the future sheet
\(\HH^n=\{x:g(x,x)=-1,\ x_0\ge1\}\). If \(\mathcal V\) and
\(\mathcal E\) are the vertex and edge sets of \(K\), the
realizations with labeled lengths \(\ell\) form the set
\begin{equation}
 X_\ell=\bigl\{x\in(\HH^n)^{\mathcal V}:
 g(x_u,x_v)=-\cosh\ell_{uv}\ (uv\in\mathcal E)\bigr\}.
 \label{eq:fiber}
\end{equation}
The equations and inequalities defining \(X_\ell\) make it a
closed real semialgebraic set. For a nonempty simplex \(\sigma\),
write \(X_\sigma\) for the matrix with columns \(x_v\), \(v\in\sigma\),
and put \(G_\sigma=(g(x_u,x_v))_{u,v\in\sigma}\) and
\(W_\sigma=\operatorname{im}X_\sigma\). Any vertex vector \(h\)
of \(\sigma\) gives an orthogonal decomposition
\(W_\sigma=\RR h\perp(W_\sigma\cap h^\perp)\).
The second summand is positive definite, so the restriction of
\(g\) to \(W_\sigma\) is nondegenerate even if the columns of
\(X_\sigma\) are dependent. Hence
\[
 G_\sigma c=0
 \quad\Longleftrightarrow\quad X_\sigma c\in W_\sigma^\perp
 \quad\Longleftrightarrow\quad X_\sigma c=0.
\]
In the Klein chart \(x_0=1\), rescaling each column \(x_v\) by
\(1/(x_v)_0\) preserves its linear span. The rescaled columns
have affine span \(W_\sigma\cap\{x_0=1\}\), of dimension
\(\dim W_\sigma-1\). Their convex hull is the Klein image of
\(P(\sigma)\). This proves
\begin{equation}
\begin{aligned}
 \operatorname{rank}G_\sigma
    &=\operatorname{rank}X_\sigma=1+\dim P(\sigma),\\
 \ker G_\sigma&=\ker X_\sigma
    =\Bigl\{c:\sum_{v\in\sigma}c_vx_v=0\Bigr\}.
\end{aligned}
 \label{eq:rankface}
\end{equation}
Every pair of distinct vertices of a simplex is an edge of \(K\).
It follows that \(G_\sigma\) is fixed on \(X_\ell\), and
\eqref{eq:rankface} fixes both the dimension of the face and all
linear relations among its vertex vectors.

\emph{Straight simplices and volume.}
Fix a total order on the vertices of \(K\) and write \([K]\)
as a sum of increasing vertex lists with their orientation signs.
We straighten each list in this order to obtain the singular
chain \(C=P_\#[K]\). The restriction to a face deletes the
corresponding vertex and leaves the others in the same order,
so \(\partial C=P_\#\partial[K]=0\). Coning from \(o\in\HH^n\)
amounts to prepending \(o\) to each list. In particular,
\(\partial(o*C)=C-o*(\partial C)=C\).

The volume form is exact both in the ambient space and on
the hyperboloids associated with the ridges. In a suitable Lorentz frame, a sheet of the unit
hyperboloid of dimension \(d\ge1\) has global coordinates
\(u\mapsto(\sqrt{1+|u|^2},u)\), \(u\in\RR^d\). For any smooth
top form \(\omega=f(u)\,\dd u_1\wedge\cdots\wedge\dd u_d\)
a primitive is
\[
 \beta=\left(\int_0^{u_1}f(v,u_2,\ldots,u_d)\,\dd v\right)
           \dd u_2\wedge\cdots\wedge\dd u_d .
\]
Only the \(u_1\)-derivative contributes to \(\dd\beta=\omega\).
For \(d=1\) the integral itself is the primitive. With \(\omega_n\)
the hyperbolic volume form and \(\dd\beta=\omega_n\), Stokes'
theorem therefore gives
\[
        V(P):=\int_{o*C}\omega_n=\int_C\beta .
\]
In particular \(V(P)\) is independent of \(o\), and the cone
sum agrees with the integral of the winding number
\cite[(7.1)--(7.2)]{odd}.

The same definition applies to rigid convex polyhedral faces.
Starting with the faces of lowest dimension, we cone each
triangulated boundary to an interior point of its face. On a
shared face the two isometries agree on the vertex vectors and
hence on their Lorentz span. They therefore transport the
subdivision in the same way \cite[Remark~7.4]{odd}.

For continuity of \(V\) we need a formula for the volume density
that remains valid when vertices become dependent. We derive it
in dimension \(d\) so that it also gives the signs of the ridge
volumes in Section~\ref{sec:real}. Let \(y_0,\ldots,y_d\) be
unit timelike vectors on one sheet in a real Lorentz space of
dimension \(d+1\), and let \(\Theta\) be an alternating
\((d+1)\)-form on
\(T=\sum_i\lambda_i y_i\), \(r=\sqrt{-g(T,T)}\) and \(Y=T/r\).
Use the standard simplex
\(\Delta^d=\{\lambda_i\ge0:\sum_{i=0}^d\lambda_i=1\}\),
with \(\lambda_0=1-\sum_{j=1}^d\lambda_j\) and orientation
\(\dd\lambda_1\wedge\cdots\wedge\dd\lambda_d\). Differentiating
the normalization gives
\[
 \partial_jY=\frac{y_j-y_0}{r}-\frac{\partial_jr}{r^2}T .
\]
Terms containing \(T\) twice vanish by alternation. Subtracting
\(\sum_{j=1}^d\lambda_j(y_j-y_0)\) from the first remaining
column gives
\[
 \begin{aligned}
 \Theta(Y,\partial_1Y,\ldots,\partial_dY)
 &=r^{-(d+1)}\Theta(T,y_1-y_0,\ldots,y_d-y_0)\\
 &=r^{-(d+1)}\Theta(y_0,\ldots,y_d).
 \end{aligned}
\]
For each \(i\), choose a Lorentz frame whose first vector is
\(y_i\). Since the \(y_j\) lie on the same sheet, \((y_j)_0\ge1\)
in this frame and \(g(y_i,y_j)=-(y_j)_0\le-1\).
With \(G=(g(y_i,y_j))\) we obtain
\[
 r^2=-\lambda^{\mathsf T}G\lambda
     \ge \Bigl(\sum_i\lambda_i\Bigr)^2=1 .
\]
For \(d=n\) and \(\Theta=\Delta\), contraction with the unit time
vector \(Y\) gives the metric volume form in the orientation with
\(Y\) first. Indeed, adjoining \(Y\) to an orthonormal tangent
frame gives Gram determinant \(-1\), so the absolute value of
the coordinate determinant is one.

The lower bound on \(r\) makes the density jointly continuous in
the vertices and \(\lambda\), even at a dependent list. As the
vertices converge, the densities converge uniformly on the compact
simplex. Summing the finitely many cone integrals proves continuity
of \(V\) on \(X_\ell\). Along a \(C^1\) arc the same bound gives a
continuous parameter derivative on the product of each compact
subinterval with the closed simplex. Thus we may differentiate
under the integral, even when two adjacent facets become coplanar.

To compare the orientation of the parameter simplex with that
of its image, put \(\kappa_i=(y_i)_0>0\),
\(S=\sum_i\kappa_i\lambda_i\) and \(\pi(y)=y/(y)_0\) in a fixed
Lorentz frame. In the Klein chart we have
\[
 \pi(Y)=\sum_i\mu_i\pi(y_i),\qquad
 \mu_i=\frac{\kappa_i\lambda_i}{S},\qquad
 \lambda_i=\frac{\mu_i/\kappa_i}{\sum_j\mu_j/\kappa_j}.
\]
The two changes of weights are inverse on the closed simplex.
Differentiating the first gives
\[
 \partial_j\mu_i=\frac{\kappa_i}{S}
 \left(\delta_{ij}-\frac{\lambda_i(\kappa_j-\kappa_0)}{S}\right),
 \qquad 1\le i,j\le d .
\]
By \(\det(I-uv^{\mathsf T})=1-v^{\mathsf T}u\),
\[
 \det\!\left(\frac{\partial\mu_i}{\partial\lambda_j}\right)
 =\frac{\prod_{i=1}^d\kappa_i}{S^d}
  \left(1-\frac{\sum_{j=1}^d\lambda_j(\kappa_j-\kappa_0)}{S}\right)
 =\frac{\prod_{i=0}^d\kappa_i}{S^{d+1}}>0 .
\]
Thus for independent vertices \(Y\) covers the geodesic simplex
once with the orientation of its ordered vertices.

\emph{Algebraic arcs.}
The given flex need only be continuous. We keep two of its
configurations and replace the portion of the flex between them
by a path in the same realization space. If they coincide, the
constant path suffices. Otherwise choose a closed box \(B\)
containing the compact image of the intervening time segment.

By Coste's triangulation theorem, a compact semialgebraic set
with finitely many marked semialgebraic subsets is semialgebraically
homeomorphic to a finite simplicial complex in such a way that
each marked set corresponds to a union of open simplices
\cite[Theorem~3.12]{coste}. Apply this to \(X_\ell\cap B\)
with the two endpoint singletons marked. Their preimages are
vertices, since each is a single open simplex of dimension zero.
The original path puts them in the same component. As the vertices
of every simplex are joined by edges, a component of a finite
complex has connected edge graph. Parametrize an edge path
linearly on successive subintervals and compose with the
triangulation map. We obtain a continuous semialgebraic path
\(\gamma:[0,1]\to X_\ell\) with the prescribed endpoints.

The same construction will apply to any two points of one
connected component. Indeed, triangulate the intersection of
\(X_\ell\) with a closed ball centered at \(x\in X_\ell\),
marking \(x\) and the part on the boundary sphere. The open star
of the vertex over \(x\) contracts to that vertex. If the image
of any open simplex of this star met the sphere, the marking
would put the image of its entire closure on the sphere, including
\(x\). Thus the image of the star misses the sphere and is open
in \(X_\ell\). Arbitrarily small balls give a basis of
path-connected neighborhoods, so every connected component of
\(X_\ell\) is path connected.

We next cut \(\gamma\) into arcs on which its coordinates are
algebraic functions of the parameter. Fix a coordinate \(Y(\xi)\)
and take the nonzero polynomials in a sign description of its
semialgebraic graph. At each interior graph point one of these
polynomials must vanish, since otherwise the signs would be
constant on a disk and the graph would contain that disk.
Their product therefore vanishes at \((\xi,Y(\xi))\) for
\(0<\xi<1\). Discard the factors depending only on \(\xi\)
and take the product \(Q\) of the distinct irreducible
factors of positive \(Y\)-degree. Outside the finite zero sets of
the discarded factors, the leading coefficient of \(Q\), and its
discriminant in \(Y\), the coordinate is a simple root of \(Q\).
The discriminant is nonzero since \(Q\) is square-free over
\(\RR(\xi)\). The implicit function theorem and continuity now
give a real analytic root on each complementary interval. Cutting
at the exceptional parameters of all coordinates produces finitely
many open arcs on which all coordinates are real analytic and
algebraic over \(\RR(\xi)\). We call these the Nash arcs of
\(\gamma\). Their endpoint values are those of the continuous path.

For the rest of the argument up to Proposition~\ref{prop:nondeg}
we assume that the facets are nondegenerate. Every face then has
a nonsingular Gram matrix, and by \eqref{eq:rankface} this holds
throughout \(X_\ell\). Gaifullin proved that on this space
\(q_F=\exp(\ii\alpha_F)\) is the restriction of a polynomial in
the vertex coordinates \cite[Lemma~9.2]{odd}. We give the
polynomial with our orientation convention in Section~\ref{sec:paths}.
On the real arc \(q_F\) lies on the unit circle. A branch of
the logarithm on a disk about its value avoiding zero gives a
local real lift \(-\ii\log q_F\) with
\(\alpha'_F=q'_F/(\ii q_F)\). This works even at a flat hinge,
where \(q_F=1\) or \(-1\).

Fix one Nash arc and a parameter \(\xi_*\) in its interior.
Adjoin the holomorphic coordinate germs at \(\xi_*\) to \(\CC(\xi)\)
to form a field \(A\) of meromorphic germs. The polynomial relations
above make \(A/\CC(\xi)\) finite, hence
\(\operatorname{trdeg}_{\CC}A=1\). The extension is separable in
characteristic zero. The function-field theorem gives any such
field a nonsingular projective model, unique up to isomorphism
inducing the identity on its function field. The model is smooth since
\(\CC\) is perfect \cite[Theorem~53.2.6 and Lemma~53.2.8]{curves}.
In our case this model is the normalization \(\mathcal C\)
of the projective \(\xi\)-line in \(A\). It is integral and hence
connected. The chosen germs specify one branch of the realization
equations, and the polynomial for \(q_F\) gives an element of
\(A^\times\) since its value at \(\xi_*\) has absolute value one.

In general a meromorphic differential can have zero residues
without vanishing. The special form of the differential in
\eqref{eq:sch} rules out this possibility.

\begin{samepage}
\begin{lemma}\label{lem:dlog}
For every real vector \(w=(w_F)_F\), the meromorphic differential \(\omega_w=\sum_F
w_F\,\dd q_F/q_F\) on \(\mathcal C\) vanishes identically if and only if
\begin{equation}
 \sum_F w_F\,\ord_p(q_F)=0\qquad\text{for every }p\in\mathcal C .
 \label{eq:res}
\end{equation}
For \(w_F=a_F\) either condition is equivalent to constancy of \(V\) on the Nash interval.
\end{lemma}
\end{samepage}
\begin{proof}
In a local parameter \(s\) at \(p\in\mathcal C\), write
\(q_F=s^{m_{pF}}u_F\) with \(u_F\) a unit and \(m_{pF}=\ord_p(q_F)\).
Taking residues of \(\dd q_F/q_F=m_{pF}\,\dd s/s+\dd u_F/u_F\)
gives \(\operatorname{res}_p\omega_w=\sum_F w_F m_{pF}\), proving
necessity. This calculation includes points over \(\xi=\infty\).
At a ramification point the local parameter \(s\) has order one,
but a parameter pulled back from the \(\xi\)-line has higher order.

Conversely, assume \eqref{eq:res}. We first replace the real
weights by integral relations among the divisors. Each \(q_F\)
has only finitely many zeros and poles on the compact curve, so
\(S=\bigcup_F\operatorname{supp}(\operatorname{div}q_F)\)
is finite and \(M=(m_{pF})_{p\in S,F}\) is an integer matrix.
The vector \(w\) lies in \(\ker_{\RR}M\). Row reduction over
\(\QQ\) expresses the pivot coordinates as rational linear
combinations of the free coordinates. Setting the free coordinates
successively equal to the standard basis vectors and clearing
denominators gives a basis \(b^{(1)},\ldots,b^{(r)}\) of the real
kernel with integer entries. For each such vector \(b\) the
meromorphic function \(Q_b=\prod_F q_F^{b_F}\) satisfies
\(Q_b=\prod_F q_F^{b_F}\) satisfies
\[
 \ord_p Q_b=(Mb)_p=0
 \quad(p\in S),\qquad
 \frac{\dd Q_b}{Q_b}=\sum_F b_F\,\frac{\dd q_F}{q_F}.
\]
At every other point each \(q_F\) is a unit. Thus \(Q_b\) has
neither zeros nor poles on the compact connected curve and is
constant by the maximum principle. For \(w=\sum_j t_j b^{(j)}\)
we obtain \(\omega_w=\sum_j t_j\,\dd Q_{b^{(j)}}/Q_{b^{(j)}}=0\).

To identify the restriction to the real interval, differentiate the
minimal polynomial \(H(\xi,z)=0\) of an arbitrary \(z\in A\).
Separability gives \(H_Z(\xi,z)\ne0\), and hence
\[
 \dd z=-\frac{H_\xi(\xi,z)}{H_Z(\xi,z)}\,\dd\xi .
\]
Thus every meromorphic differential is a multiple of \(\dd\xi\).
Its generator is nonzero because differentiation of the chosen
germs sends \(\xi\) to \(1\). Write \(\omega_a=f\,\dd\xi\).
As an identity of germs at \(\xi_*\), \eqref{eq:sch} gives
\[
 f(\xi)=\sum_F a_F\,\frac{q'_F(\xi)}{q_F(\xi)}
       =-(n-1)\ii\,V'(\xi).
\]
If \(V\) is constant on the interval, \(f\) is the zero germ and
hence the zero element of \(A\). Conversely, if \(\omega_a=0\),
the sum in the middle vanishes near \(\xi_*\). Its summands are
real analytic on the whole open interval because the phases never
vanish there. The identity theorem and \eqref{eq:sch} give \(V'=0\)
throughout that interval.
\end{proof}

\section{Facet lattices and closed chains of ridges}\label{sec:paths}
Fix a Nash arc and a point \(p\) on its smooth projective curve.
To prove the relation in Lemma~\ref{lem:dlog}, we interpret
the order at a ridge as a signed number of steps between the
lattices of its incident facets. This lets us group ridges by
the lattice edges their paths cross.

Choose a local parameter \(s\) at \(p\). The completed local ring
\(\OO=\CC[[s]]\) has fraction field \(D=\CC((s))\) and residue
field \(k=\CC\). Laurent expansion embeds \(A\) in \(D\) and
identifies the order at \(p\) with the exponent of the first
nonzero term. We may therefore regard the vertex vectors as
elements of \(E=D^{n+1}\). Their coordinates can have poles at
\(p\), but the Gram entries on each face belong to
\(\RR\subset\OO\) and keep their values on reduction modulo \(s\).

By a lattice we mean the \(\OO\)-span \(L\) of a \(D\)-basis
of the ambient space. Its dual is \(L^\#=\{w:g(w,L)\subset\OO\}\).
Given lattices \(L,L'\), choose a basis \(u_i\) of \(L\) in
which \(L'=\bigoplus_i\OO s^{m_i}u_i\). Such a basis exists by
the elementary-divisor theorem over a discrete valuation ring.
Indeed, a power of \(s\) puts \(L'\) inside \(L\), where Smith
normal form applies. Undoing the scaling gives the relative
exponents \(m_i\), unique up to permutation.

For a nondegenerate face \(S\) let
\(M_S=\sum_{v\in S}\OO x_v\). Its fixed real Gram matrix \(G_S\)
has index one and nonzero determinant, hence is invertible over
\(\OO\). In its vertex span, for \(c\in D^{|S|}\),
\[
 X_Sc\in M_S^\#\quad\Longleftrightarrow\quad
 G_Sc\in\OO^{|S|}\quad\Longleftrightarrow\quad c\in\OO^{|S|}.
\]
In particular \(M_S^\#=M_S\) in that span.

For a facet \(\sigma\) we need one further vector to complete
\(M_\sigma\) to a lattice in \(E\). Order its vertices, denote
the resulting list by \(X_\sigma\) and define \(N^0_\sigma\) by
\(g(N^0_\sigma,w)=\Delta(X_\sigma,w)\). Repeating a column gives
\(N^0_\sigma\perp X_\sigma\). On the real arc this nonzero
vector spans a spacelike line, so its squared norm \(h\) is
positive. The matrix of \(g\) in our coordinates is
\(\operatorname{diag}(-1,1,\ldots,1)\), so
\(\det\operatorname{Gram}(Y)=-\Delta(Y)^2\) for any full list
\(Y\). Applied to \(Y=(X_\sigma,N^0_\sigma)\), this gives
\[
 h\,\det G_\sigma
   =-\Delta(X_\sigma,N^0_\sigma)^2=-h^2 .
\]
Consequently \(h=-\det G_\sigma\) throughout the arc and hence
in \(A\). Put \(N_\sigma=N^0_\sigma/\sqrt{-\det G_\sigma}\),
using the positive real square root, and put
\[
                 L_\sigma=M_\sigma\perp\OO N_\sigma .
\]
Each summand is self-dual in its span. Thus \(L_\sigma\) is
self-dual in \(E\) and depends only on the facet, since a change
of order can at most reverse \(N_\sigma\). In particular, we get
the same lattice whichever ridge of \(\sigma\) we use to describe it.

We now compare the lattices across a ridge. Write its vertices
in increasing order as \(F=(f_1,\ldots,f_{n-1})\), using the same
letter for a vertex and its vector. Put
\(X_F=(f_1,\ldots,f_{n-1})\) and \(h_F=\sqrt{-\det G_F}\).
For an ordered face \(S\) of \(\rho\), let \([\rho:S]\) denote
the coefficient of \([S]\) in \(\partial[\rho]\). Name the two
facets at \(F\) so that \([\sigma:F]=-1\) and \([\tau:F]=+1\).
If \(a,b\) are their respective opposite vertices, then
\([\sigma]=-[a,F]\) and \([\tau]=[b,F]\), since deletion of the
first vertex has sign \(+1\). For \(z=a,b\), set
\(\mathbf b_z=(g(f_i,z))_i\). The normal equations for projection
onto the vertex span of \(F\) and the block determinant for
\(G_{Fz}=\operatorname{Gram}(F,z)\) give
\[
 \begin{aligned}
 z_\perp&=z-X_FG_F^{-1}\mathbf b_z,\\
 r_z^2:=g(z_\perp,z_\perp)
   &=-1-\mathbf b_z^{\mathsf T}G_F^{-1}\mathbf b_z
     =\det G_{Fz}/\det G_F>0 .
 \end{aligned}
\]
The determinant ratio is positive because both real Gram matrices
have index one. Thus \(r_a,r_b\) are positive constants. Put
\(u=a_\perp/r_a\) and \(v=b_\perp/r_b\).

The real normal plane \(F^\perp\) is Euclidean. In an orthonormal
basis \(w,w'\) its extended Gram determinant gives
\(\Delta(F,w,w')^2=-\det G_F=h_F^2\). Choose the order of this
basis so that \(\Delta(F,w,w')=h_F\). The rule
\(g(Jx,y)=\Delta(F,x,y)/h_F\) then gives \(Jw=w'\) and
\(Jw'=-w\). In particular \(J^2=-1\), \(J\) is skew-adjoint, and
\(\Delta(F,u,Ju)=h_F\). The defining rule uses the nondegenerate
pairing on \(F^\perp\) and coefficients in \(A\), so these
identities extend to the function field.

The vectors \(u,v\) are the inward unit conormals to the ridge
in its two facets. To see this, take \(y\) in the relative interior
of the real ridge. The tangent at \(y\) towards \(z=a,b\) is a
positive multiple of \(z+g(z,y)y\). As \(y\) belongs to the
real span of \(F\), projection onto \(F^\perp\) leaves a positive
multiple of \(z_\perp\).

We determine the sense of rotation from the boundary orientation.
Let \(\mathbf t\) be a positive tangent frame for the ordered
ridge at \(y\), so \((y,\mathbf t)\) and \(F\) orient the same
Lorentz subspace. In \(\sigma\) the outward conormal is \(-u\)
and the induced boundary orientation is opposite to that of \(F\).
The signs cancel, so \((u,\mathbf t)\) orients \(\sigma\).
With the time vector first and \(d=n-2\), moving the transverse
pair past the \(d\) ridge tangents contributes \((-1)^{2d}=1\).
The transposition of \(Ju,u\) cancels the sign of \(-Ju\). Hence
\[
 \Delta(y,-Ju,u,\mathbf t)=\Delta(y,\mathbf t,u,Ju)>0,
\]
since \((y,\mathbf t)\) has the orientation of \(F\) and
\(\Delta(F,u,Ju)=h_F>0\). Hence the exterior unit normal of
\(\sigma\) is \(-Ju\). In Gaifullin's convention the positive
quarter-turn takes this exterior normal to the inward conormal \(u\)
\cite[\S9, Lemma~9.2]{odd}. It is exactly \(J\). The oriented
angle from \(u\) to \(v\) consequently has
\[
 \cos\alpha_F=g(u,v),\qquad
 \sin\alpha_F=g(Ju,v)=\frac{\Delta(F,a,b)}{h_Fr_ar_b}.
\]
In the determinant we may replace the projected vectors by
\(a,b\) because the subtracted columns lie in the span of \(F\).
The formulas hold also for coplanar facets, and we obtain
\begin{equation}
 q_F^{\pm1}=g(u,v)\ \pm\ \ii\,\frac{\Delta(F,u,v)}{h_F}.
 \label{eq:samephase}
\end{equation}
Here \(g(u,v)=(g(a,b)-\mathbf b_a^{\mathsf T}G_F^{-1}
\mathbf b_b)/(r_ar_b)\), and the sine has denominator \(h_Fr_ar_b\).
Both denominators are constant, so the plus sign gives the
polynomial for \(q_F\) used in Section~\ref{sec:arcs}. The two
expressions are inverses in \(A^\times\) and hence in \(D^\times\),
even at a zero or pole of the phase.

To see how the order enters the lattice, diagonalize the rotation
in the complexified normal plane. For a unit transverse vector
\(w\), put \(e_\pm(w)=(w\pm\ii Jw)/\sqrt2\) and write
\(e_\pm=e_\pm(u)\). Since \(u,Ju\) are orthonormal, both \(e_+\)
and \(e_-\) are isotropic and \(g(e_+,e_-)=1\). If \(c=g(u,v)\)
and \(\delta=g(Ju,v)\), then \(q_F=c+\ii\delta\) by
\eqref{eq:samephase}. In the basis \(u,Ju\) we have
\[
 \begin{gathered}
 v=cu+\delta Ju,\qquad Jv=-\delta u+cJu,\\
 e_\pm(v)=(c\mp\ii\delta)e_\pm=q_F^{\mp1}e_\pm .
 \end{gathered}
\]

Now \(a=X_FG_F^{-1}\mathbf b_a+r_a u\), with constant
coefficients and \(r_a\in\OO^\times\). Subtracting the first term
and dividing by \(r_a\) puts \(u\) in \(M_\sigma\), so
\(M_\sigma=M_F\perp\OO u\).
Both \(Ju\) and \(N_\sigma\) have norm one on its normal line, so
\(Ju=\pm N_\sigma\). The columns of \(e_+,e_-\) in the basis
\(u,Ju\) have determinant \(-\ii\), a unit. Applying the same
argument to \(b\) and using \(q_F=s^{\nu_F}\varepsilon_F\) with
\(\nu_F=\ord_p(q_F)\), \(\varepsilon_F\in\OO^\times\), we obtain
the following equalities of lattices in \(E\).
\begin{align}
 L_F(j)&=M_F\oplus\OO s^{-j}e_+\oplus\OO s^j e_-,\qquad j\in\mathbb Z,\label{eq:latticepath}\\
 L_\sigma&=L_F(0),\qquad L_\tau=L_F(\nu_F).\notag
\end{align}
At the second endpoint the factors \(\varepsilon_F^{\pm1}\)
are units, so only the powers of \(s\) affect the spans of the
null generators. Their Gram matrix in \(L_F(j)\) is
\(\left(\begin{smallmatrix}0&1\\1&0\end{smallmatrix}\right)\),
which makes \(L_F(j)\) self-dual.

Let \(\gamma_F\) traverse these lattices in order from \(0\)
to \(\nu_F\). The indices decrease when the phase has a pole.
Distinct indices give distinct lattices because
\(L_F(j)\cap De_+=\OO s^{-j}e_+\). Thus the path crosses
\(|\nu_F|\) distinct edges, with no crossing when \(\nu_F=0\).
Let \(\mathcal E_p\) be the finite set of edges traversed by all
the \(\gamma_F\). Each is an unordered pair of self-dual lattices
in \(E\) with relative exponents \((-1,0,\ldots,0,1)\). Two
paths share an edge precisely when the unordered pairs of
lattices agree in \(E\).

Orient each \(e\in\mathcal E_p\). For the chosen order on \(F\),
let \(c_{eF}\) be \(+1\) or \(-1\) according as \(\gamma_F\)
crosses \(e\) in its chosen direction or in reverse, and let it be
zero if the path misses \(e\). The crossing ridges give the chain
\[
                    Z_e=\sum_F c_{eF}[F]\in C_{n-2}(K;\mathbb Z).
\]
We can test whether \(Z_e\) is closed one face at a time.
For an \((n-3)\)-face \(H\), the only terms that enter its
boundary coefficient come from ridges \(F\supset H\).
Every lattice on such a path contains \(M_F\supset M_H\).
Write \(T_H\) for the graph of self-dual lattices containing
\(M_H\), with the edge relation just described. Splitting off
\(M_H\) will reduce this graph to the following ternary case.

\begin{samepage}
\begin{lemma}\label{lem:tree}
Let \(W\) be a nondegenerate ternary quadratic space over \(D=\CC((s))\) admitting
a self-dual lattice. Its self-dual lattices, with adjacency defined by the relative
exponents \((-1,0,1)\), form a tree.
\end{lemma}
\end{samepage}
\begin{proof}
Serre's tree theorem states that for a discrete valuation ring
with uniformizer \(s\) and fraction field \(D\), the graph of
homothety classes of lattices in \(D^2\) is a tree when neighbors
have representatives \(s\Lambda\subsetneq\Lambda'\subsetneq\Lambda\)
with quotient \(\Lambda/\Lambda'\) of residue dimension one
\cite[Ch.~II, \S1, Theorem~1]{serre}. We construct an isomorphism
from that graph to the graph in the statement.

Take \(W_0=\mathfrak{sl}_2(D)\) with
\(\beta(X,Y)=\tfrac12\operatorname{tr}(XY)\) and
\(L_0=\mathfrak{sl}_2(\OO)\). Lemma~\ref{lem:split} in
Appendix~\ref{app:ternary} identifies \(W\) with \(W_0\) and
shows that the self-dual lattices are precisely the conjugates
of \(L_0\) by \(\operatorname{PGL}_2(D)\).
For a rank-two lattice \(\Lambda\subset D^2\), put
\[
  \mathfrak s(\Lambda)=
       \{X\in\mathfrak{sl}_2(D):X\Lambda\subseteq\Lambda\}.
\]
For \(A\in\operatorname{GL}_2(D)\) and \(\lambda\in D^\times\),
the preservation condition \(X\Lambda\subseteq\Lambda\) gives
\[
 \mathfrak s(\lambda\Lambda)=\mathfrak s(\Lambda),\qquad
 \mathfrak s(A\Lambda)=A\mathfrak s(\Lambda)A^{-1}.
\]
By \(\mathfrak s(\OO^2)=L_0\) and the conjugacy statement in
Lemma~\ref{lem:split}, the resulting map on homothety classes is
surjective. To compare two classes, take elementary-divisor bases
and scale one of the lattices so that the change of basis is
\(\operatorname{diag}(s^r,1)\), \(r\ge0\). On the
basis of Appendix~\ref{app:ternary}, with \(H_0\) the traceless
diagonal matrix whose first entry is one, conjugation acts by
\begin{equation}
 H_0\longmapsto H_0,\qquad E_{12}\longmapsto s^r E_{12},\qquad
 E_{21}\longmapsto s^{-r}E_{21}.
 \label{eq:adjointstep}
\end{equation}
It follows from \eqref{eq:adjointstep} that the relative exponents
in dimension three are \((-r,0,r)\). Thus the two ternary lattices
coincide exactly when \(r=0\), which proves injectivity on
homothety classes. They are adjacent exactly when \(r=1\),
the condition that the rank-two lattices have representatives
satisfying \(s\Lambda\subsetneq\Lambda'\subsetneq\Lambda\)
and \(\dim_k(\Lambda/\Lambda')=1\). Hence
\([\Lambda]\mapsto\mathfrak s(\Lambda)\) is a graph isomorphism,
and the result follows from Serre's theorem.
\end{proof}

To apply Lemma~\ref{lem:tree}, fix \(H=(h_1,\ldots,h_{n-2})\)
and put \(W=(D M_H)^\perp\). The Gram matrix \(G_H\) is invertible
over \(\OO\), so \(\dim_D W=(n+1)-(n-2)=3\). If \(L=L^\#\)
contains \(M_H\), the orthogonal projection of each \(x\in L\)
onto \(D M_H\) is
\[
 \pi_H x=X_H G_H^{-1}\bigl(g(h_i,x)\bigr)_i .
\]
Here \(g(h_i,x)\in\OO\) by self-duality and \(G_H^{-1}\) has
entries in \(\OO\), so \(\pi_Hx\in M_H\). Subtracting \(\pi_H x\)
leaves a vector in \(L\cap W\). Thus \(L=M_H\perp(L\cap W)\),
and the orthogonal decomposition gives
\(L^\#=M_H^\#\perp(L\cap W)^\#\), with each dual taken in its
own span. Since \(L=L^\#\) and \(M_H=M_H^\#\), it follows that
\(L\cap W=(L\cap W)^\#\) in \(W\). In particular a facet through
\(H\) supplies a self-dual lattice in \(W\). The inverse map is
The inverse map is \(\Lambda\mapsto M_H\perp\Lambda\).
In adapted bases the common summand \(M_H\) adds \(n-2\) zero
relative exponents, so these maps also identify the edges in
\(T_H\) with the edges of the ternary tree.

We use this tree only for the coefficient at \(H\). Cutting
one edge allows us to express every relevant crossing as a
difference of values at the two incident facets.

\begin{figure}[htbp]
\centering
\begin{tikzpicture}[x=9.5mm,y=7.5mm,>=stealth]
  \draw[thin] (-3,0)--(-3.7,.50) (-3,0)--(-3.6,-.60)
    (-1.4,0)--(-1.9,.78) (1.4,0)--(1.85,-.75)
    (3,0)--(3.65,.58) (3,0)--(3.75,-.43);
  \draw[thick] (-3,0)--(3,0);
  \draw[->,thick] (-.45,0)--(.37,0);
  \foreach \x in {-3,-1.4,1.4,3} {\fill (\x,0) circle (1.9pt);}
  \node[above right=2pt] at (-3,0) {\(L_\sigma\)};
  \node[above left=2pt] at (3,0) {\(L_\tau\)};
  \node[above=2pt] at (0,0) {\(e\)};
  \node[below] at (-1.65,-.62) {\(\scriptstyle b_{H,e}=0\)};
  \node[below] at (1.65,-.62) {\(\scriptstyle b_{H,e}=1\)};
\end{tikzpicture}
\caption{Cutting \(T_H\) at an oriented edge \(e\). The path from
\(L_\sigma\) to \(L_\tau\) crosses from the side with \(b_{H,e}=0\)
to the side with \(b_{H,e}=1\), so \(c_{eF}=+1\).}
\label{fig:cut}
\end{figure}
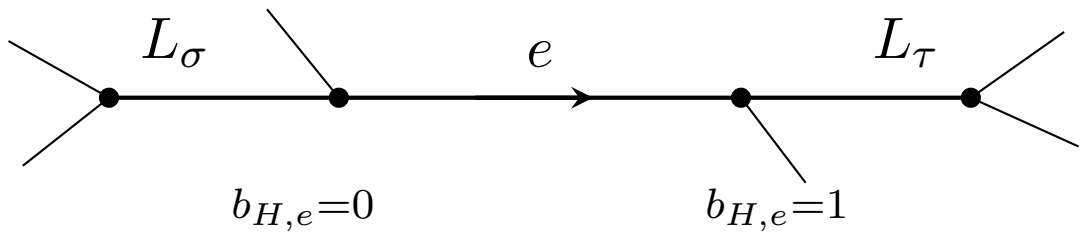

\begin{samepage}
\begin{lemma}\label{lem:closure}
For each oriented edge \(e\in\mathcal E_p\), the integral
ridge chain \(Z_e=\sum_F c_{eF}[F]\) is closed. Reversing \(e\)
gives \(Z_{-e}=-Z_e\).
\end{lemma}
\end{samepage}
\begin{proof}
Fix an oriented \((n-3)\)-face \(H\). If \(e\) belongs to \(T_H\),
removing its open edge separates that tree into two components.
Let \(b_{H,e}\) take the value zero on the component of the tail
and one on the component of the head. If \(e\) lies outside
\(T_H\), put \(b_{H,e}=0\) on \(T_H\). In that case every step
of a ridge path through \(H\) misses \(e\), since \(T_H\) has
the edge relation induced from \(E\).

For \(F\supset H\) let \(L_0,\ldots,L_r\) be the path from
\(L_\sigma\) to \(L_\tau\) in traversal order. On a step the
increment \(b_{H,e}(L_{i+1})-b_{H,e}(L_i)\) is zero away from
\(e\), and is the crossing sign on \(e\). The path uses \(e\)
at most once by \eqref{eq:latticepath}. Its signed crossing
coefficient is therefore the sum of these increments, also when
\(r=0\). Telescoping and using \([\sigma:F]=-1,\ [\tau:F]=+1\) give
\begin{equation}
 c_{eF}=b_{H,e}(L_\tau)-b_{H,e}(L_\sigma)
       =\sum_{\rho\supset F}[\rho:F]\,b_{H,e}(L_\rho).
 \label{eq:cutcoefficient}
\end{equation}
Figure~\ref{fig:cut} illustrates a positive crossing.

Keep \(H\) and \(e\) fixed. Each facet \(\rho\supset H\)
has two ridges between \(H\) and \(\rho\). Both give the same
lattice \(L_\rho\), so the same value \(b_{H,e}(L_\rho)\)
occurs in their two contributions. We can therefore multiply
\eqref{eq:cutcoefficient} by \([F:H]\) and collect terms by
facet to obtain
\[
 \sum_{F\supset H}[F:H]c_{eF}
 =\sum_{\rho\supset H} b_{H,e}(L_\rho)
      \sum_{H\subset F\subset\rho}[\rho:F][F:H]=0 .
\]
The inner sum is the coefficient of \(H\) in \(\partial^2[\rho]\).
Indeed, if \(H\) omits the vertices in positions \(i<j\), the
two deletion orders give \((-1)^{i+j-1}\) and \((-1)^{j+i}\).
They cancel within each \(\rho\), even if the link of \(H\)
is disconnected. This proves that \(Z_e\) is closed. Reversing \(e\) negates each
crossing coefficient and hence the chain.
\end{proof}

\section{Orientations and real hyperbolic cycles}\label{sec:real}
Fix \(p\) and an oriented lattice edge \(e=(L,L')\in\mathcal E_p\).
The sign \(c_{eF}\) in Lemma~\ref{lem:closure} records how
the path of \(F\) crosses \(e\). To recover \(\nu_F=\ord_p(q_F)\)
we also need to know whether the index \(j\) in \(L_F(j)\)
increases or decreases from \(L\) to \(L'\). This second sign
will give the orientation of the ridge in a hyperbolic
realization of the cycle.

All the ridges crossing \(e\) must be compared in the same
space. In the nondegenerate quadratic space \(L/sL\) put
\[
 I_e=(sL'+sL)/sL,\qquad U_e=I_e^\perp/I_e.
\]
On any ridge path containing \(e\), we read the step from
\(L\) to \(L'\). By \eqref{eq:latticepath} we may write
\[
 L=M\perp(\OO x+\OO y),\qquad
 L'=M\perp(\OO s^{-1}x+\OO s y)
\]
with \(M\) the ridge lattice and \(x,y\) null vectors satisfying
\(g(x,y)=1\). For a decreasing step we take \(x\) on the other null line.
Thus \(I_e=k\bar x\), where \(\bar x=x\bmod sL\), is isotropic
and \(\dim_k U_e=n-1\). Moreover,
\[
 L\cap L'=M\oplus\OO x\oplus s\OO y,\qquad
 s(L+L')=sM\oplus\OO x\oplus s\OO y .
\]
Reduction of \(L\cap L'\) in \(L/sL\) has image
\(I_e^\perp=(M/sM)\oplus k\bar x\). Its composition with the
projection to \(U_e\) has kernel \(s(L+L')\), giving the isomorphism
\[
 (L\cap L')/s(L+L')\ \xrightarrow{\ \sim\ }\ U_e,\qquad
 [z]\longmapsto [z\bmod sL].
\]
Since \(g(L\cap L',s(L+L'))\subset s\OO\), the pairing on the
left is \(g\bmod s\). This quotient is symmetric in \(L,L'\),
so it identifies \(U_e\) and \(U_{-e}\) isometrically. Every
crossing gives the same class to a vertex vector in \(L\cap L'\).
The choice of parameter also has no effect, since replacing
\(s\) by \(\varepsilon s\), \(\varepsilon\in\OO^\times\), preserves
\(L_F(j)\), the submodule \(s(L+L')\) and the line \(I_e\).

The orientation enters through the coordinate determinant
\(\Delta\). On any basis of \(L\) the square of its value is
the negative of the Gram determinant, a unit by self-duality.
Thus \(\Delta\) induces a nonzero form \(\overline\Delta_L\)
on \(L/sL\). Lift \(y_i\in U_e\) to \(\tilde y_i\in I_e^\perp\).
For any \(0\ne d\in I_e\) and \(f\in L/sL\) with \(g(d,f)=1\),
define
\begin{equation}
 B_e(y_1,\ldots,y_{n-1})
       =\ii\,\overline\Delta_L(\tilde y_1,\ldots,\tilde y_{n-1},d,f).
 \label{eq:orient}
\end{equation}
The value is independent of the lifts, since adding a multiple
of \(d\) to a column leaves the determinant unchanged. Any other
choice of the last two vectors has the form \(d'=\lambda d\),
\(f'=\lambda^{-1}f+w\), with \(\lambda\in k^\times\) and
\(w\in I_e^\perp\). The two scalar factors cancel, and the term
with \(w\) vanishes because all \(n+1\) arguments lie in the
\(n\)-dimensional space \(I_e^\perp\). This proves that
\eqref{eq:orient} defines an alternating form on \(U_e\).
Writing \(\bar g\) for the induced pairing, we claim that
\begin{equation}
 B_e(y_1,\ldots,y_{n-1})^2
       =-\det\bigl(\bar g(y_i,y_j)\bigr)_{i,j=1}^{n-1}.
 \label{eq:edgegram}
\end{equation}
Indeed, the Gram matrix \(G_{\rm ext}\) of the lifted tuple in
\eqref{eq:orient} uses the entries \(G=(\bar g(y_i,y_j))\),
\(a_i=g(\tilde y_i,f)\) and \(b=g(f,f)\). In block form it gives
\[
 G_{\rm ext}=\begin{pmatrix}G&0&a\\0^{\mathsf T}&0&1\\
                              a^{\mathsf T}&1&b\end{pmatrix},
 \qquad \det G_{\rm ext}=-\det G .
\]
Expanding along the row of \(d\) gives the last equality.
Since \(\overline\Delta_L^2=-\det G_{\rm ext}\), the factor
\(\ii\) in \eqref{eq:orient} gives
\(B_e^2=-\overline\Delta_L^2=\det G_{\rm ext}=-\det G\).

For a ridge this fixes the determinant up to sign. We compute
the sign first for increasing index and then for the reverse edge.

\begin{samepage}
\begin{lemma}\label{lem:sign}
For a ridge \(F\), write \(\bar F^{\,e}\) for its ordered vertex
reductions in \(U_e\) at a crossing of \(e\). Then
\[
 \nu_F=\sum_{e:\ c_{eF}\ne0}c_{eF}\,\frac{B_e(\bar F^{\,e})}{h_F},
 \qquad B_e(\bar F^{\,e})/h_F\in\{1,-1\}
        \quad(c_{eF}\ne0).
\]
When \(e\) is fixed we write \(\bar F=\bar F^{\,e}\).
\end{lemma}
\end{samepage}
\begin{proof}
Consider the increasing step \(e_j=(L_F(j),L_F(j+1))\).
For the last two arguments of \eqref{eq:orient} use the
reductions of \(x=s^{-j}e_+\) and \(y=s^je_-\). Their pairing
is one. The powers of \(s\) cancel in the determinant, and
\[
 \Delta(F,e_+,e_-)=-\ii\,\Delta(F,u,Ju)=-\ii h_F.
\]
Reduction at the tail of \(e_j\) therefore gives
\(B_{e_j}(\bar F)=h_F\).

To compare \(e=(L,L')\) with its reverse, return to the
decomposition with \(I_e=k\bar x\). Each tuple in the common
quotient has representatives \(z_1,\ldots,z_{n-1}\in M\).
At the tail \(L'\) of \(-e\), the image of \(sL\) is spanned
by \(sy\bmod sL'\), with dual vector \(s^{-1}x\bmod sL'\).
The same representatives now give
\[
 \Delta(z_1,\ldots,z_{n-1},sy,s^{-1}x)
       =-\Delta(z_1,\ldots,z_{n-1},x,y).
\]
This identity holds before reduction, with the same coordinate
determinant on both lattices. Reducing modulo \(s\) gives
\(B_{-e}=-B_e\) on the common quotient.

Suppose \(F\) crosses \(e\). Let \(\delta_{eF}=+1\) if the chosen
orientation of \(e\) agrees with increasing \(j\) on \(L_F(j)\),
and \(-1\) otherwise. The calculation for \(e_j\) and the reversal
formula determine the first sign below. The path runs from \(0\)
to \(\nu_F\), which determines the second.
\begin{equation}
 \frac{B_e(\bar F)}{h_F}=\delta_{eF},
 \qquad c_{eF}=\operatorname{sgn}(\nu_F)\,\delta_{eF}.
 \label{eq:crosssign}
\end{equation}
In the product the two factors \(\delta_{eF}\) cancel, so each
crossing contributes \(\operatorname{sgn}(\nu_F)\). There are
\(|\nu_F|\) crossings by \eqref{eq:latticepath}. For \(\nu_F=0\)
the sum is empty.

In the examples it is convenient to order the ridges separately.
An odd permutation of the vertices of \(F\) interchanges
\(\sigma,\tau\) and replaces \(J\) by \(-J\). The phase is unchanged
because skew-adjointness gives
\(g(v,u)+\ii g(-Jv,u)=g(u,v)+\ii g(Ju,v)=q_F\).
The new null generators are \(q_F e_-\) and \(q_F^{-1}e_+\).
Writing \(q_F=s^{\nu_F}\varepsilon_F\) and discarding only unit
factors, the lattice with new index \(j\) is
\[
 M_F\oplus\OO s^{\nu_F-j}e_-\oplus\OO s^{j-\nu_F}e_+
     =L_F(\nu_F-j).
\]
Thus the path runs backwards and \(c_{eF}\) changes sign.
Since \([F]\) and \(B_e(\bar F)\) also change sign, both the
term of \(Z_e\) and the summand in the order formula are unchanged.
\end{proof}

Fix \(e\). We now realize the chain \(Z_e\) geometrically. Two
ridges in its support are adjacent if they share an abstract
\((n-3)\)-face, regardless of other intersections of their
images. The issue is that \(U_e\) is complex. A real Gram
matrix for each ridge gives a real span for that ridge, and we
must show that these spans agree along every common face of
codimension one.

\begin{samepage}
\begin{lemma}\label{lem:real}
In each adjacency component of \(Z_e\), the real spans of all
ordered reduced ridges coincide inside \(U_e\). Their vertices
belong to a single sheet of its unit hyperboloid. Straightening
the component there gives a cycle of signed volume zero for the
orientation induced by \(B_e\). In particular,
\begin{equation}
 \sum_{F:\,c_{eF}\ne0} c_{eF}\,\frac{B_e(\bar F)}{h_F}\,a_F=0 .
 \label{eq:edgezero}
\end{equation}
\end{lemma}
\end{samepage}
\begin{proof}
Put \(d=n-2\). Each ridge \(F\) crossing \(e=(L,L')\)
satisfies \(M_F\subset L\cap L'\). If a vertex \(v\) occurs in
several crossing ridges, its image in \(U_e\) is always the class
\(\bar x_v\) of the same vector \(x_v\). For vertices of one ridge
the pairings are constant, so reduction modulo \(s\) gives
\(\bar g(\bar x_i,\bar x_l)=g(x_i,x_l)\).
Pairing any relation \(\sum_i c_i\bar x_i=0\), \(c_i\in k\),
with each \(\bar x_l\) gives \(G_Fc=0\), hence \(c=0\).
There are \(d+1=\dim_k U_e\) such vectors, so they identify
\(M_F/sM_F\) isometrically with \(U_e\).
Write \(Z_{e,j}\) for the sum over the \(j\)-th component and
\(K_{e,j}\) for the subcomplex generated by its ridges.
Two such subcomplexes may meet in lower-dimensional faces.
However, all supporting ridges through a codimension-one face
\(H\) of \(K_{e,j}\) belong to this one component. The coefficient
of \(H\) in \(\partial Z_{e,j}\) is therefore its coefficient in
\(\partial Z_e\), which vanishes by Lemma~\ref{lem:closure}.
Thus each component is itself a cycle.

We first show that adjacent ridges span the same real subspace.
For a supporting ridge \(F\) let \(R_F\subset U_e\) be the real
span of its reduced vertices. They form a complex basis with
real Gram matrix \(G_F\) of signature \((d,1)\), so
\(R_F\otimes_\RR\CC=U_e\). Suppose \(F\) and \(F'\) share
\(H=(h_1,\ldots,h_d)\), where \(h_i\) denotes the reduced
vector. Put \(S_H=\operatorname{span}_\RR(h_1,\ldots,h_d)\).
For the remaining vertex \(y\) of \(F\), write
\(b_y=(\bar g(h_i,y))_i\in\RR^d\) and \(X_H=(h_1,\ldots,h_d)\).
The normal component \(v_y=y-X_HG_H^{-1}b_y\) is orthogonal
to every \(h_i\), by the projection equations for \(G_H\).
Replacing \(y\) by \(v_y\) in \((H,y)\) is a change of basis of
determinant one. The new Gram matrix is block diagonal with blocks
\(G_H\) and \(\bar g(v_y,v_y)\). The subtracted projection has
squared norm \(b_y^{\mathsf T}G_H^{-1}b_y\). Since \(\bar g(y,y)=-1\),
\begin{equation}
 \bar g(v_y,v_y)=-1-b_y^{\mathsf T}G_H^{-1}b_y
                 =\frac{\det G_F}{\det G_H}>0 .
 \label{eq:realheight}
\end{equation}
Both determinants are negative since both real Gram matrices have
index one. The same calculation applies to the opposite vertex
\(y'\) of \(F'\). The vectors \(v_y,v_{y'}\) lie in the same
complex orthogonal line \((S_H\otimes_\RR\CC)^\perp\).
Writing \(v_{y'}=\lambda v_y\) in this line and using the
complex bilinearity of \(\bar g\) gives
\[
 \lambda^2=\frac{\bar g(v_{y'},v_{y'})}{\bar g(v_y,v_y)}
           =\frac{\det G_{F'}/\det G_H}{\det G_F/\det G_H}>0.
\]
The square here is the ordinary complex square. With
\(r_y,r_{y'}\) the positive square roots of the squared norms
in \eqref{eq:realheight}, we get \(\lambda=\pm r_{y'}/r_y\).
Both values are real. The projections onto \(S_H\) also have
real coefficients
\(G_H^{-1}b_y\) and \(G_H^{-1}b_{y'}\). We conclude that
\[
 R_{F'}=S_H\oplus\RR v_{y'}=S_H\oplus\RR v_y=R_F .
\]
Fix \(F_0\) in the component and put \(R=R_{F_0}\).
These are equalities of subspaces of a single \(U_e\), so they
give \(R_F=R\) along any adjacency path from \(F_0\). There
are no choices of identifications to reconcile around a loop.

It remains to choose the sheet in \(R\). Fix a unit vertex \(h\)
of a supporting ridge and let \(y\) be any vertex of that ridge.
The common Gram matrix gives
\(-\bar g(h,y)=\cosh\ell_{hy}\ge1\), with \(\ell_{hh}=0\).
In the decomposition \(y=\lambda h+y_\perp\), \(y_\perp\in h^\perp\),
we have
\[
 \lambda=-\bar g(h,y)>0,\qquad
 \lambda^2=1+\bar g(y_\perp,y_\perp).
\]
The sign of \(\lambda\) distinguishes the sheets and is positive
at \(h\), so the vertices of this ridge lie on the sheet of \(h\).
Even for \(d=1\), adjacent ridges share a vertex. Starting at
\(F_0\) we thus obtain a single sheet \(\mathcal H_{e,j}\) for
the whole component.

We orient this sheet by \(B_e\). Indeed, if \(C\) is the real
coordinate matrix of \(y_0,\ldots,y_d\in R\) in the basis
\(\bar F_0\), then
\[
 B_e(y_0,\ldots,y_d)=\det(C)B_e(\bar F_0)\in\RR,
 \qquad B_e(\bar F_0)=\pm h_{F_0}.
\]
Put \((\Omega_{e,j})_Y=B_e(Y,\,\cdot\,,\ldots,\,\cdot\,)\).
For an orthonormal tangent frame \(v_1,\ldots,v_d\) at \(Y\),
the Gram determinant of \(Y,v_1,\ldots,v_d\) is \(-1\).
By \eqref{eq:edgegram}, \(B_e(Y,v_1,\ldots,v_d)^2=1\),
so \(\Omega_{e,j}\) is the metric volume form for this orientation.

To apply Stokes' theorem we use the fixed vertex order of
Section~\ref{sec:paths} in the passage from simplicial to singular
chains. When we reorder vertices in a determinant, we account
for the permutation by its sign on the fixed generator. For
\(\bar F=(y_0,\ldots,y_d)\), denote by \(\operatorname{str}(\bar F)\)
the straight simplex \(Y=T/r\), where \(T=\sum_i\lambda_i y_i\)
and \(r=\sqrt{-\bar g(T,T)}\). On \(\lambda_i=0\) its restriction
is the straightening of the list with \(y_i\) deleted. Since the
surviving labels keep their order, these restrictions agree as
parametrized simplices. They give a map
\(\Phi_{e,j}:|K_{e,j}|\to\mathcal H_{e,j}\) with
\[
 \partial\bigl((\Phi_{e,j})_\#Z_{e,j}\bigr)
       =(\Phi_{e,j})_\#(\partial Z_{e,j})=0 .
\]
The straight simplices are smooth. To compute their signed
volumes, we apply the density formula of Section~\ref{sec:arcs}
to \(B_e\), obtaining
\begin{equation}
 B_e(Y,\partial_1Y,\ldots,\partial_dY)
        =r^{-(d+1)}B_e(y_0,\ldots,y_d).
 \label{eq:straightorientation}
\end{equation}
The original and reduced simplices have the same Gram matrix
\(G_F\). The common factor in their volume integrals is
\[
 I(G_F)=\int_{\Delta^d}
     (-\lambda^{\mathsf T}G_F\lambda)^{-(d+1)/2}
       \,\dd\lambda_1\cdots\dd\lambda_d .
\]
The integrand is positive and \(r^2=-\lambda^{\mathsf T}G_F\lambda\)
for both vertex lists. In the original vertex span choose its
Lorentz volume form to be positive on the ordered list. Its
value there has square \(-\det G_F\), so it equals \(h_F\).
The Klein parametrization of Section~\ref{sec:arcs} covers each
nondegenerate simplex once. Applying the density formula in the
original span and then \eqref{eq:straightorientation} on the
reduced sheet gives
\[
 a_F=h_F I(G_F),\qquad
 \int_{\operatorname{str}(\bar F)}\Omega_{e,j}
       =B_e(\bar F) I(G_F)=\frac{B_e(\bar F)}{h_F}\,a_F .
\]
Choose a primitive \(\beta_{e,j}\) with
\(\dd\beta_{e,j}=\Omega_{e,j}\) on this sheet as in
Section~\ref{sec:arcs}. On an increasing \((d-1)\)-face \(H\)
of \(K_{e,j}\) set
\(\theta_{e,j}([H])=\int_{\operatorname{str}(\bar H)}\beta_{e,j}\)
and extend by orientation and linearity. When \(d=1\), this
is the value of the primitive at the vertex \(\bar H\).
Every incident ridge of the component induces the same
parametrized face \(\operatorname{str}(\bar H)\) in the common
quotient. Stokes' theorem on each ordered \(F\) therefore gives
\[
 \frac{B_e(\bar F)}{h_F}\,a_F
   =\int_{\operatorname{str}(\bar F)}\Omega_{e,j}
   =\sum_{\substack{H\subset F\\\dim H=d-1}}
                   [F:H]\,\theta_{e,j}([H]).
\]
Multiplying by \(c_{eF}\) and interchanging the finite sums yields
\[
 \sum_{F\ \mathrm{in}\ Z_{e,j}} c_{eF}\frac{B_e(\bar F)}{h_F}\,a_F
 =\sum_{\dim H=d-1}\theta_{e,j}([H])
          \sum_{\substack{F\ \mathrm{in}\ Z_{e,j}\\F\supset H}}
                          [F:H]c_{eF}=0 .
\]
The inner sum is the coefficient of \([H]\) in
\(\partial Z_{e,j}\). All ridges through \(H\) in the support
of the cycle lie in this component, so it vanishes by
Lemma~\ref{lem:closure}. Every supporting ridge occurs
in exactly one component, so summing over \(j\) proves
\eqref{eq:edgezero}.
\end{proof}

We can now sum in either order. Fixing a ridge recovers the
order of its phase, and fixing a lattice edge gives the signed
volume of a cycle.

\begin{samepage}
\begin{proposition}\label{prop:nondeg}
If each facet is nondegenerate, the dihedral phases on the curve
of every Nash arc satisfy \eqref{eq:pointwise}. The generalized
oriented volume is constant along every continuous fixed-edge-length
flex with these face metrics.
\end{proposition}
\end{samepage}
\begin{proof}
Fix a Nash arc and a point \(p\) on its curve. Multiply the
order formula of Lemma~\ref{lem:sign} by \(a_F\) and sum over
the ridges. Both sums are finite. After we group terms by edge
and then by component, Lemma~\ref{lem:real} identifies each
term \(c_{eF}B_e(\bar F^{\,e})a_F/h_F\) with the signed volume
of the corresponding simplex of \(Z_{e,j}\). Hence
\begin{equation}
\begin{aligned}
 \sum_F a_F\ord_p(q_F)
   &=\sum_{e\in\mathcal E_p}
       \sum_{F:\,c_{eF}\ne0} c_{eF}\,\frac{B_e(\bar F^{\,e})}{h_F}\,a_F\\
   &=\sum_{e\in\mathcal E_p}\ \sum_j
        \int_{(\Phi_{e,j})_\# Z_{e,j}}\Omega_{e,j}=0 .
\end{aligned}
\label{eq:placeidentity}
\end{equation}
The last equality holds separately on each sheet by Stokes'
theorem, as in \eqref{eq:edgezero}. As \(p\) varies,
\eqref{eq:placeidentity} gives all the relations in \eqref{eq:res}
with \(w_F=a_F\). By Lemma~\ref{lem:dlog} the volume is constant
on the open arc.

To compare any two times of the original continuous flex, join the
corresponding configurations by the piecewise Nash path \(\gamma\)
of Section~\ref{sec:arcs}.
Every facet on this path has full rank by \eqref{eq:rankface}.
Let \(0=\xi_0<\cdots<\xi_m=1\) be the breakpoints, and \(v_i\)
the constant volume on \((\xi_{i-1},\xi_i)\), obtained using the
parameter curve of that particular arc. For \(1\le i<m\),
continuity on \(X_\ell\) gives
\[
 v_i=\lim_{\xi\uparrow\xi_i}V(\gamma(\xi))
     = V(\gamma(\xi_i))
     =\lim_{\xi\downarrow\xi_i}V(\gamma(\xi))=v_{i+1}.
\]
The same one-sided continuity gives \(V(\gamma(0))=v_1\) and
\(V(\gamma(1))=v_m\). These are the volumes of the two original
configurations.
\end{proof}

\subsection*{Eight triangular ridges at one place}
In dimension four the terms of \eqref{eq:placeidentity}
are signed areas. We show how one point of the curve selects
the eight triangles in one of Gaifullin's area relations.
Let \(P_u\) be a cross-polytope of the simplest type in \(\HH^4\)
with opposite pairs \(a_i,b_i(u)\), \(i\in[4]=\{1,2,3,4\}\).
A triangular ridge omits exactly one pair. For a fixed omitted
pair \(k\), the eight choices from the other pairs give
\[
 \mathcal R_k=\{F_{I,J}: I\sqcup J=[4]\setminus\{k\}\},\qquad
 F_{I,J}=\{a_i:i\in I\}\cup\{b_j:j\in J\}.
\]
We use the oriented angle of \cite[\S2]{cross} and give the
complex the orientation determined by the ordered facet
\(T=[a_1,a_2,a_3,a_4]\). With \(s_i,s'_i\) the signs selecting
future vertices in Appendix~\ref{app:cross}, put
\(\chi=\prod_{i=1}^4s_i\) and \(\delta_i=s_i s'_i\).
Under the ambient orientation specified at the start of
\cite[\S4]{cross}, \(m\) points inward along \(T\) for
\(\chi=1\) and outward for \(\chi=-1\). Thus the exterior unit
normal is \(m_T=-\chi m\).

We determine the common sign at the ridge
\(F_{S_k,\varnothing}\) of \(T\), where
\(S_k=[4]\setminus\{k\}\). Its transverse plane is spanned by
\(n_k,m\). Projecting the two vertices \(a_k,b_k(u)\) of
\eqref{eq:crosscoords} onto this plane and dividing by positive
lengths gives the inward unit conormals
\[
 u_a=s_k n_k,\qquad
 u_b=s'_k(\cos\varphi_k\,n_k+\sin\varphi_k\,m),\qquad
 \varphi_k=2\arctan(\lambda_k u).
\]
The positive quarter-turn \(J\) takes \(m_T\) to \(u_a\). Hence
\(Ju_a=-m_T=\chi m\), and the base angle \(\alpha\) satisfies
\[
 \cos\alpha=g(u_a,u_b)=\delta_k\cos\varphi_k,\qquad
 \sin\alpha=g(Ju_a,u_b)=\chi s'_k\sin\varphi_k .
\]
Since \(\chi s'_k=\delta_k\chi s_k\), these two equalities give
\[
 q_{F_{S_k,\varnothing}}(u)
 =\delta_k\exp(\ii\chi s_k\varphi_k),\qquad
 \exp(\ii\varphi_k)=\frac{1+\ii\lambda_k u}{1-\ii\lambda_k u}.
\]
For the other seven ridges put
\[
 X_k=\{j<k:\delta_j=1\}\cup\{j>k:\delta_j=-1\},\qquad
 \epsilon_{I,J}=\chi s_k(-1)^{|J\cap X_k|}.
\]
Gaifullin's relation between neighboring ridges
\cite[\S4, (4.2), preprint (6)]{cross} reverses the angle when
\(a_j\) is replaced by \(b_j\) with \(j\in X_k\), and preserves it
otherwise. This relation survives simultaneous reversal of all angles.
Starting from the computed base angle, applying it once for each
\(j\in J\), and using \(0<\lambda_1<\cdots<\lambda_4\), we obtain
\begin{equation}
 q_{F_{I,J}}(u)=\delta_k
   \left(\frac{1+\ii\lambda_k u}{1-\ii\lambda_k u}\right)^{\epsilon_{I,J}}.
 \label{eq:crossphase}
\end{equation}
For comparison, the exponent in
\cite[Lemma~4.1, (4.1), preprint (5)]{cross} is
\(s_k(-1)^{|J\cap X_k|}\), the value obtained by taking \(m\)
inward for every choice of signs. With the exterior normal
\(m_T\) specified above, the two formulas agree for \(\chi=1\)
and give reciprocal phases for \(\chi=-1\). In the latter
case all the orders change sign at once, which leaves the area
relation unchanged.

The parameter curve is the projective \(u\)-line by the rational
coordinates in Appendix~\ref{app:cross}. At \(p_k=\ii/\lambda_k\)
the numerator for group \(k\) has a simple zero and the denominator
equals \(2\). For \(l\ne k\), the numerator and denominator at \(p_k\) are
\(1-\lambda_l/\lambda_k\) and \(1+\lambda_l/\lambda_k\).
Both are nonzero because the parameters are positive and distinct.
Writing \(a_{I,J}\) for the unsigned area of \(F_{I,J}\),
we obtain the following specialization of \eqref{eq:placeidentity}.
\begin{equation}
 \sum_F a_F\ord_{p_k}(q_F)
   =\sum_{F_{I,J}\in\mathcal R_k}\epsilon_{I,J}\,a_{I,J}
   =\chi s_k\!\sum_{I\sqcup J=[4]\setminus\{k\}}
               (-1)^{|J\cap X_k|}a_{I,J}=0 .
 \label{eq:crossarea}
\end{equation}
Dividing by \(\chi s_k\) gives equation~(7.4) of Gaifullin's
Theorem~7.6, numbered (14) in the preprint \cite{cross}.
The orders at \(-p_k\) have the opposite signs. At infinity
the fraction in \eqref{eq:crossphase} tends to \(-1\), so
all phase orders vanish outside the eight points
\(\{\pm p_1,\ldots,\pm p_4\}\). Gaifullin also proved that the
constant volume of this family is zero \cite[Theorem~7.8]{cross}.
In Appendix~\ref{app:cross} we identify the one lattice edge
crossed at \(p_k\) and compute the individual signed areas
for explicit parameter values.

\section{Reduction to nondegenerate facets}\label{sec:finish}
A facet of deficient rank stays collapsed by \eqref{eq:rankface}.
It contributes zero to the volume, but simply deleting it can
leave an unpaired boundary. Gaifullin follows admissible paths of
facets to decompose the winding number into those of nondegenerate
families on fixed domains \cite{odd}. This construction works in
either parity in the positive-length configuration spaces of
\cite{odd}. His small-edge theorem also allows zero lengths
\cite{small}.

We allow arbitrary finite lengths, including zero. To apply
Proposition~\ref{prop:nondeg} we need the same closed pieces at
every time. We obtain them by subdividing the reference images
and pairing faces according to the trajectories of their vertices.

\begin{samepage}
\begin{proposition}\label{prop:deg}
Let \(P_t\), \(t\in I\), be a continuous flex as in
Theorem~\ref{thm:main}, allowing degenerate faces. There exist
finitely many fixed, closed, oriented simplicial
\((n-1)\)-pseudomanifolds \(K_1,\ldots,K_N\) and continuous
fixed-edge-length families \(P_{j,t}:|K_j|\to\HH^n\), defined on
the whole interval \(I\), with nondegenerate facets and
\begin{equation}
             V(P_t)=\sum_{j=1}^N V(P_{j,t})\qquad(t\in I).
 \label{eq:degvol}
\end{equation}
If every original facet is degenerate, take \(N=0\).
\end{proposition}
\end{samepage}

We begin with the transport of a subdivision. Set \(m=n-1\)
and choose \(t_*\in I\). For each simplex \(\sigma\) let
\(Q_\sigma\) be its convex image in the Klein ball at \(t_*\).
A point of a collapsed simplex may have several expressions in
terms of its vertices. By \eqref{eq:rankface}, however,
\(\ker X_\sigma(t_*)=\ker G_\sigma=\ker X_\sigma(t)\), so the rule
\begin{equation}
 T_{\sigma,t}\Big(\sum_{v\in\sigma}c_v x_v(t_*)\Big)
          =\sum_{v\in\sigma}c_v x_v(t)
 \label{eq:celltransport}
\end{equation}
is independent of the expression chosen and defines a linear
map between the two spans. For coefficient vectors \(c,d\),
\[
 g\bigl(X_\sigma(t)c,X_\sigma(t)d\bigr)
    =c^{\mathsf T}G_\sigma d
    =g\bigl(X_\sigma(t_*)c,X_\sigma(t_*)d\bigr).
\]
Interchanging \(t_*\) and \(t\) in \eqref{eq:celltransport}
gives the inverse. The isometry takes the reference sheet to the
sheet of the moving vertices because it takes a reference vertex
to a future unit vector. On a face \(\tau\subseteq\sigma\),
\(T_{\sigma,t}\) agrees with \(T_{\tau,t}\) on the vertex vectors
and hence on their span. For continuity in \(t\) at a fixed
reference vector, choose any one coefficient vector \(c\) at
\(t_*\). Its image \(X_\sigma(t)c\) depends continuously on \(t\).

We need a subdivision that respects all face images, including
overlaps inside a collapsed facet. In the Klein chart describe
each affine hull by equations and each \(Q_\sigma\) inside its
hull by facet inequalities. Extend the affine functionals to
the ambient chart and cut the convex hull of all reference
vertices by their zero hyperplanes. The signs are constant in
each relatively open cell. Such a cell is either disjoint from
\(Q_\sigma\) or contained in it, in which case its closure is
also contained in \(Q_\sigma\). The barycentric subdivision of
this finite polyhedral complex therefore triangulates every
\(Q_\sigma\), including those that are points.

Let \(q\) be a vertex of the triangulation of \(Q_\sigma\),
with future unit lift \(\widehat q\). Write
\(q=\sum_v\mu_v\pi(x_v(t_*))\) in the affine chart \(x_0=1\),
where \(\mu_v\ge0\) and \(\sum_v\mu_v=1\). Since \(\pi(x)=x/x_0\),
\[
 \widehat q=\frac{1}{\sqrt{-g(q,q)}}
                 \sum_v\frac{\mu_v}{(x_v(t_*))_0}\,x_v(t_*).
\]
Thus \(\widehat q\) belongs to the span on which
\eqref{eq:celltransport} is defined, even if the convex expression
for \(q\) is nonunique. We label this occurrence by its trajectory
\[
        \eta_{\sigma,q}\colon I\longrightarrow\HH^n,\qquad
        \eta_{\sigma,q}(t)=T_{\sigma,t}\widehat q .
\]
Let \(\mathcal Y\) be the finite set of these functions, identifying
two labels precisely when they agree on all of \(I\). In the
abstract simplex \(\Sigma(\mathcal Y)\) on this set, the labeled
triangulation of \(Q_\sigma\) defines a subcomplex \(A_\sigma\).
Indeed, evaluation at \(t_*\) followed by Klein projection recovers
each vertex \(q\), so relabeling is a simplicial isomorphism onto
\(A_\sigma\).

Restriction of \(T_{\sigma,t}\) to the span of a face
\(\tau\subseteq\sigma\) gives \(A_\tau\subseteq A_\sigma\).
More generally, suppose \(\tau,\tau'\subseteq\sigma\) have
reference images containing the same subdivision vertex \(q\).
Then
\[
 T_{\tau,t}\widehat q=T_{\sigma,t}\widehat q
                    =T_{\tau',t}\widehat q\qquad(t\in I).
\]
This equality holds even when the two face images overlap in
their relative interiors. For unrelated faces, agreement at
one time need not persist. The two cone vertices in
Appendix~\ref{app:hinge}, for instance, agree at \(\theta=0\)
but have distinct trajectories on every open interval containing
zero.

We now express cancellation in the complex of trajectory labels.
Use augmented simplicial chains with integer coefficients, so
\(\partial[v]=1\) in degree zero. Put \(D_{-1}=\mathrm{id}_{\mathbb Z}\).
For \(j\ge0\) define
\[
 D_j:C_j(K;\mathbb Z)\longrightarrow
          C_j\bigl(\Sigma(\mathcal Y);\mathbb Z\bigr),\qquad
 D_j[\sigma]\in C_j(A_\sigma;\mathbb Z).
\]
When \(\dim Q_\sigma=j\), orient \(Q_\sigma\) by its ordered
image vertices and transfer its subdivision chain to \(A_\sigma\).
This orientation agrees with the straightening because the
Klein change of barycentric weights in Section~\ref{sec:arcs}
has positive Jacobian. Put \(D_j[\sigma]=0\) if
\(\dim Q_\sigma<j\) and extend by linearity.

The point to check is what happens when a simplex collapses
but some of its boundary faces keep their full dimension.

\begin{samepage}
\begin{lemma}\label{lem:subchain}
For the trajectory labels of the common subdivision, the maps
\(D_j\) form a homomorphism of augmented integral chain complexes.
In particular, for every oriented \(j\)-simplex,
\begin{equation}
             \partial D_j[\sigma]=D_{j-1}(\partial[\sigma])
             \qquad (j\ge1).
 \label{eq:subdivisionboundary}
\end{equation}
This holds for every dimension of the face image \(Q_\sigma\),
including when vertices coincide.
\end{lemma}
\end{samepage}
\begin{proof}
In degree zero, \(D_0[v]\) is one vertex label, so its augmentation
equals \(1=D_{-1}\partial[v]\). Assume the chain identity is known
through degree \(j-1\).
When \(\dim Q_\sigma=j\), the ordered vertices of \(\sigma\)
are affinely independent in the Klein chart. The \(i\)-th face
of \(Q_\sigma\) is then \(Q_{\sigma_i}\) with
\(\sigma_i=[v_0,\ldots,\widehat v_i,\ldots,v_j]\).
Each interior codimension-one simplex of the subdivision occurs
twice with opposite induced orientations. The remaining boundary
simplices lie in the subdivisions of the \(Q_{\sigma_i}\), where
the labels agree by restriction of \(T_{\sigma,t}\). With the
boundary orientation of the ordered simplex their sum is
\[
           \partial D_j[\sigma]
             =\sum_{i=0}^j(-1)^i D_{j-1}[\sigma_i]
             =D_{j-1}(\partial[\sigma]).
\]

Suppose \(\dim Q_\sigma<j\) and put \(z=D_{j-1}(\partial[\sigma])\).
All face labels lie in \(A_\sigma\), so \(z\in C_{j-1}(A_\sigma;\mathbb Z)\).
By induction \(\partial z=D_{j-2}(\partial^2[\sigma])=0\) in
the ambient complex. This equality holds in \(A_\sigma\) as well,
since inclusion is injective on chains. For \(j=1\) it is the
augmentation identity \(1-1=0\).

If \(\dim A_\sigma<j-1\), the chain group containing \(z\)
vanishes. The remaining case is \(\dim A_\sigma=j-1\).
Here \(A_\sigma\) triangulates a nonempty convex polytope,
so straight-line contraction to a point gives
\(\widetilde H_{j-1}(A_\sigma;\mathbb Z)=0\).
The dimension bound now turns this homology statement into an
equality of chains. In the augmented complex of \(A_\sigma\),
\[
 z\in\ker\partial_{j-1}
   =\operatorname{im}\bigl(\partial_j:C_j(A_\sigma)\to C_{j-1}(A_\sigma)\bigr)
   =0,
\]
since \(C_j(A_\sigma)=0\). Thus \(z=\partial D_j[\sigma]\),
as required in \eqref{eq:subdivisionboundary}.

For vertices \(u,v\) of one simplex the distance is prescribed.
prescribed. If they coincide at any time, then
\(-g(x_u(t),x_v(t))=\cosh\ell_{uv}=1\) for every \(t\).
Indeed \(g(x_v-x_u,x_u)=0\) and
\(g(x_v-x_u,x_v-x_u)=-2-2g(x_u,x_v)=0\).
The restriction of \(g\) to \(x_u^\perp\) is positive definite,
so \(x_v(t)=x_u(t)\) throughout \(I\). In particular
\(\partial D_1[u,v]=0=D_0[v]-D_0[u]\) on a zero-length edge.

Even with positive edge lengths, a collapsed triangle explains
why the subdivision must respect all face images. If \(v\) lies
strictly between \(u\) and \(w\) at the reference time, then the
subdivision of \(Q_{[u,w]}\) contains the image of \(v\) as a
vertex. Its label is the trajectory of \(v\) by
\eqref{eq:celltransport}. Orienting the subsegments from \(u\)
to \(w\) gives
\[
       D_1[v,w]-D_1[u,w]+D_1[u,v]=0
          \quad\text{in }C_1(A_{[u,v,w]};\mathbb Z).
\]

\end{proof}

We must keep track of individual copies when applying the chain
identity to \([K]\). Let \(\mathcal T\) consist of all oriented
top simplex occurrences in the subdivisions of the nondegenerate
original facets. Fix a total order on \(\mathcal Y\). For each
\(C\in\mathcal T\), write \([S_C]\) for its increasing simplex of
labels and \(\epsilon_C\) for its orientation relative to this
order. Then
\[
 Z_{\rm sub}:=D_m([K])=\sum_{C\in\mathcal T}\epsilon_C[S_C],
 \qquad \partial Z_{\rm sub}=D_{m-1}(\partial[K])=0
\]
by Lemma~\ref{lem:subchain}. Two terms with opposite signs on the
same label set cancel in this chain, yet both copies remain in
\(\mathcal T\).

For instance, let \(K=\partial[v_0,\ldots,v_n]\), with a zero edge
\(v_0v_1\) and \(x_{v_1},\ldots,x_{v_n}\) independent. The facets
omitting \(v_0\) and \(v_1\) have identical vertex trajectories
and opposite signs. All other facets collapse, so \(Z_{\rm sub}=0\)
even though both subdivisions contribute top copies. Pair the
interior faces within each subdivision and the corresponding
boundary faces across the two subdivisions. The result is the
double of a simplex with its induced triangulation.

In general we pair occurrences with opposite incidences and then
subdivide the resulting face classes into flags. This last step
distinguishes copies that have the same vertices.

\begin{samepage}
\begin{lemma}\label{lem:pairing}
There exists a pairing of the codimension-one face occurrences of
the copies in \(\mathcal T\), fixed throughout \(I\). Each pair
has opposite incidences and the same trajectory labels. For each
connected component of the pairing graph, the order complex of its
face classes is a closed oriented simplicial \(m\)-pseudomanifold.
Its straight realizations vary continuously, with nondegenerate
facets and fixed positive edge lengths.
\end{lemma}
\end{samepage}
\begin{proof}
We follow the construction of a pseudomanifold from a cycle
\cite[\S2]{bfp}. For a set \(R\) of \(m\) labels in increasing
order, let \(\mathcal B_R^+\) and \(\mathcal B_R^-\) be the
positive and negative occurrences of faces with those labels
among the oriented copies. Taking the coefficient of the oriented
face \([R]\) in the boundary gives
\[
 \#\mathcal B_R^+-\#\mathcal B_R^-
     =\operatorname{coeff}_{[R]}(\partial Z_{\rm sub})
     =\operatorname{coeff}_{[R]}\bigl(D_{m-1}(\partial[K])\bigr)=0 .
\]
Choose a bijection \(\mathcal B_R^+\to\mathcal B_R^-\) once
for each \(R\), matching vertices by their labels. The bijection
acts on occurrences, so any multiplicity is retained even when
several top copies have the same label set.

For a future timelike vector \(w\) put \(N(w)=w/\sqrt{-g(w,w)}\).
Write the common labels of a matched pair as
\(\eta_1,\ldots,\eta_m\) in the chosen order. In these barycentric
coordinates the straightened map on either face is
\[
 \lambda\longmapsto N\!\left(\sum_{i=1}^m\lambda_i\eta_i(t)\right),
 \qquad \lambda\in\Delta^{m-1},\quad t\in I .
\]
The two maps thus agree pointwise throughout \(I\). Even
infinitely many intersections of two distinct trajectories do
not identify their labels, since the pairing uses equality of
functions on \(I\).

Let \(\mathcal G\) be the graph with the oriented copies as
vertices and the chosen pairs as edges. We describe its face
identifications explicitly to see why they give a simplicial
complex after subdivision.
For a nonempty label set \(S\) occurring in a copy, form the
subgraph \(\mathcal G_S\) on copies containing \(S\). Retain an
edge exactly when the label set of its paired face contains \(S\).
Two occurrences of \(S\) are identified precisely when their
copies lie in one connected component \(\Gamma\) of \(\mathcal G_S\).
Write their class as \((S,\Gamma)\), identifying a component with
its vertex set. If \(\varnothing\ne U\subseteq S\), all edges of
\(\mathcal G_S\) are edges of \(\mathcal G_U\). Hence \(\Gamma\)
lies in a unique component \(\Gamma_U\) of \(\mathcal G_U\).
Define
\[
 (U,\Gamma')\le (S,\Gamma)
   \quad\Longleftrightarrow\quad U\subseteq S\
                       \text{ and }\ \Gamma\subseteq\Gamma'.
\]
The inclusions compose, and for \(U=S\) containment of components
forces equality. Thus the classes below or equal to \((S,\Gamma)\)
correspond bijectively to its nonempty label subsets via
\(U\mapsto(U,\Gamma_U)\). In particular, following a loop of
pairings preserves every subface.

If \(|S|=m+1\), no paired face contains \(S\). Hence
\(\mathcal G_S\) has no edges, and top copies with identical
label sets remain distinct. If \(|R|=m\), each copy containing
\(R\) has just one boundary face with those labels. The partner
must lie in a different copy, since distinct faces in one copy
have different label sets. Thus every vertex of \(\mathcal G_R\)
has degree one. Each component consists of two vertices joined
by an edge, so each codimension-one class has exactly two incident
top copies.

Let \(K_j\) be the order complex of the face classes in the
\(j\)-th component of \(\mathcal G\). Given a flag, represent its
largest face in a top copy. The subface description realizes
all smaller members there as well. The Boolean face lattice
of this copy extends the flag to every rank, so \(K_j\) is
pure of dimension \(m\).

A codimension-one flag missing its highest rank extends into
the two incident top copies. If a lower rank is missing, the
sets on either side of the gap are \(S_-\subset S_+\) with
\(S_+\setminus S_-=\{a,b\}\), using \(S_-=\varnothing\) at the bottom.
The subfaces of the upper class are indexed uniquely by their subsets.
Thus precisely \(S_-\cup\{a\}\) and \(S_-\cup\{b\}\) can fill
the gap.

To see strong connectivity, a full flag within a copy corresponds
to a permutation \(\pi\) of its \(m+1\) labels through the nested
sets \(\{\eta_{\pi(0)},\ldots,\eta_{\pi(k)}\}\), \(0\le k\le m\).
An adjacent transposition changes just one intermediate face.
Such transpositions connect all flags in a copy. A full flag of
a paired boundary face extends into both copies, and the pairing
graph is connected within this component. This proves strong
connectivity of \(K_j\).

Order the vertices of each flag by increasing rank. Relative to
this order, give a full flag in \(C\) the sign
\(\epsilon_C\operatorname{sgn}\pi\), with \(\pi\) measured in
the increasing order of \(S_C\). Across an interior face the two
permutations differ by one adjacent transposition. They omit
the same rank on taking their boundary, so their incidences cancel.
For a boundary flag let \(a\) be the index in \(S_C\) of the last
label added, numbered from \(0\), and \(\rho\) the permutation
of the remaining ordered labels \(R\). Moving label \(a\) to the
end gives \(\operatorname{sgn}\pi=(-1)^{m-a}\operatorname{sgn}\rho\).
Deleting the top flag vertex therefore induces the sign
\[
 (-1)^m\epsilon_C\operatorname{sgn}\pi
      =\epsilon_C(-1)^a\operatorname{sgn}\rho .
\]
The factor \(\epsilon_C(-1)^a\) is the incidence of the increasing
face \(R\) in \(C\). Its partner has the opposite incidence and
the same permutation \(\rho\), so the two boundary flags also
cancel. This completes the construction of the closed oriented
pseudomanifold.

We realize its vertices by normalized sums. For a face class
\(E\) with label set \(S\), put
\[
     b_E(t)=N\Big(\sum_{\eta\in S}\eta(t)\Big),\qquad
     P_{j,t}(\lambda)=N\Big(\sum_{i=0}^k\lambda_i b_{E_i}(t)\Big)
\]
on a flag \(E_0<\cdots<E_k\) with barycentric coordinates
\(\lambda_i\). The sums are future timelike by the same-sheet
inequality of Section~\ref{sec:arcs}. Shared subflags have the
same labels throughout \(I\), so these finitely many continuous
maps agree on the overlaps and define a continuous map on
\(|K_j|\times I\).

At \(t_*\) the Klein image of \(b_E\) lies in the relative
interior of its face. Indeed, it is a convex combination of all
the vertices with positive weights proportional to their time
coordinates. We proceed by induction on the dimension of a face
of a copy. Coning the
triangulated boundary from this interior point gives one flag
simplex for each boundary flag, with disjoint interiors. The
apex lies outside the affine hull of each facet, so each cone
raises the dimension by one.

To compare orientations, order the vertices of the copy as
\(\eta_{\pi(0)},\ldots,\eta_{\pi(m)}\). The \(i\)-th flag vertex
uses precisely the labels through position \(i\), each with positive
weight.
Its barycentric column therefore vanishes below row \(i\) and
has a positive entry in row \(i\). The triangular matrix has
positive determinant in this order. Returning to the increasing
label order contributes \(\operatorname{sgn}\pi\), precisely the
factor in the incidence calculation.

In a copy transported by
\(T=T_{\sigma,t}\), one has \(N(Tw)=TN(w)\) since \(T\) preserves
\(g\) and the sheet. Thus on each flag in the copy,
\[
 b_E(t)=T b_E(t_*),\qquad P_{j,t}(\lambda)=T P_{j,t_*}(\lambda).
\]
Thus every flag simplex stays nondegenerate. For an edge
\(E<E'\), the reference points \(b_E(t_*),b_{E'}(t_*)\)
lie in the relative interiors of a proper face and its coface
in a common copy. They are distinct, and the isometry \(T\)
preserves their strictly positive distance for all \(t\in I\).
\end{proof}

\begin{proof}[Proof of Proposition~\ref{prop:deg}]
Take the fixed domains and families of Lemma~\ref{lem:pairing},
retaining all top occurrences of \(D_m([K])\) before cancellation.
We compare the integrals on each original facet separately,
so overlaps between different facets cause no difficulty.
Fix \(t\in I\) and choose \(\dd\beta=\omega_n\) as in
Section~\ref{sec:arcs}. For a nondegenerate facet \(\sigma\),
write \(\mathcal F_\sigma\) for the oriented top flags obtained by
the two subdivisions and \(s_{\upsilon,t}\) for the oriented
straight simplex of \(\upsilon\). Put \(T=T_{\sigma,t}\).
On the reference facet and each flag simplex the map at time \(t\)
is the composite with \(T\), by \eqref{eq:celltransport} and
\(T N(w)=N(Tw)\). Restrict \(\beta\) to the moving sheet before
taking its pullback by \(T\). Then
\[
 \int_{P_t[\sigma]}\beta
   =\int_{P_{t_*}[\sigma]}T^*\beta
   =\sum_{\upsilon\in\mathcal F_\sigma}
            \int_{s_{\upsilon,t_*}}T^*\beta
   =\sum_{\upsilon\in\mathcal F_\sigma}\int_{s_{\upsilon,t}}\beta .
\]
The middle equality uses the partition at \(t_*\) and the flag
orientations verified in Lemma~\ref{lem:pairing}. The positive
Klein change of barycentric coordinates in Section~\ref{sec:arcs}
permits each integral to be taken over its oriented image. For a
collapsed \(\sigma\), the straight simplex factors through the
sheet in its vertex span, of dimension
\(\operatorname{rank}G_\sigma-1<m\) by \eqref{eq:rankface}.
Its pullback of the \(m\)-form \(\beta\) is zero.
Regroup the same oriented occurrences by their component \(K_j\).
By the cone formula for each closed chain,
\[
 \begin{aligned}
 V(P_t)=\int_{(P_t)_\#[K]}\beta
 &=\sum_{\sigma:\ \dim Q_\sigma=m}
       \ \sum_{\upsilon\in\mathcal F_\sigma}\int_{s_{\upsilon,t}}\beta\\
 &=\sum_{j=1}^N\int_{(P_{j,t})_\#[K_j]}\beta
  =\sum_{j=1}^N V(P_{j,t}).
 \end{aligned}
\]
Occurrences retain their original multiplicities even when images
overlap. The sum is empty if every original facet is collapsed.
\end{proof}

\begin{proof}[Proof of Theorem~\ref{thm:main}]
Fix any \(t_0,t_1\in I\). The domains and families supplied by
Proposition~\ref{prop:deg} are the same at both times. Each family
has fixed edge lengths and nondegenerate facets throughout \(I\),
which are the hypotheses of Proposition~\ref{prop:nondeg}. Using
\eqref{eq:degvol} at both endpoints gives
\[
 V(P_{t_1})-V(P_{t_0})
   =\sum_{j=1}^N\bigl(V(P_{j,t_1})-V(P_{j,t_0})\bigr)=0 .
\]
For an outward-oriented embedded boundary of a bounded region
\(D\), triangulate \(D\) compatibly with its boundary by the
hyperplane subdivision in Klein coordinates used above. Stokes'
theorem on the oriented top simplices cancels the interior faces
in pairs and gives \(\int_{P_\#[K]}\beta=\int_D\omega_n\).
Thus the invariant is the usual enclosed volume.
\end{proof}

For nondegenerate facets, expressing the ridge volumes in a
basis over \(\QQ\) separates the order identity into integral
relations. Each one fixes a sum of dihedral angles modulo
\(\pi\).

\begin{corollary}\label{cor:dehn}
Let \(n\ge3\) and let the fixed length data of \(K\) make all
facets nondegenerate. Then the Dehn invariant
\[
 \mathcal D(P)=\sum_F a_F\otimes(\alpha_F\bmod\pi\mathbb Z)
       \quad\text{in }\RR\otimes_{\mathbb Z}(\RR/\pi\mathbb Z)
\]
is constant on each connected component of \(X_\ell\).
\end{corollary}
\begin{proof}
Write the finitely many ridge volumes in a \(\QQ\)-basis of their
span, and let \(N\) clear the denominators of their coordinates.
Dividing each basis element by \(N\) gives \(\QQ\)-independent real
numbers \(b_1,\ldots,b_r\) such that
\[
 a_F=\sum_{h=1}^r n_{hF} b_h,\qquad n_{hF}\in\mathbb Z .
\]
The \(a_F\) are fixed by the lengths, so the same integers work on
the entire component. At any point \(p\) of the curve of a Nash arc,
\eqref{eq:placeidentity} gives
\[
 0=\sum_{h=1}^r b_h\Bigl(\sum_F n_{hF}\,\ord_p(q_F)\Bigr).
\]
By independence over \(\QQ\), each inner sum is zero. This integer
is the order at \(p\) of \(Q_h=\prod_F q_F^{\,n_{hF}}\).
Since this holds at every point of the curve, the principal-divisor
argument in Lemma~\ref{lem:dlog} makes every \(Q_h\) constant.

The functions \(Q_h\) are continuous on \(X_\ell\), since the
phases there are continuous and nonzero. Any two realizations in
one component are joined by a piecewise Nash path by
Section~\ref{sec:arcs}. The constant values of \(Q_h\) on its
successive open arcs agree at their common endpoints by continuity.
Now \(Q_h=\exp(\ii\sum_F n_{hF}\alpha_F)\) determines the angle
sum modulo \(2\pi\mathbb Z\), and hence its class modulo
\(\pi\mathbb Z\). Bilinearity gives
\[
 \mathcal D(P)
   =\sum_{h=1}^r b_h\otimes
       \Bigl(\sum_F n_{hF}\alpha_F\bmod\pi\mathbb Z\Bigr).
\]
Every term is fixed on the component. This also follows from
the volume criterion of Gaifullin and Ignashchenko
\cite[(2.7), Theorem~3.1]{dehn}.
\end{proof}

\appendix
\section{A triangular hinge and a closed suspension}\label{app:hinge}
We first compute the order of a single dihedral phase. Closing
the hinge to a suspension will then show how four such orders
give an area identity at one point of the parameter curve.

Take the coordinate basis \(e_0,\ldots,e_4\) of \(\RR^{4,1}\),
with \(e_0\) future timelike. Let two tetrahedra share the
ordered ridge \(F=(f_1,f_2,f_3)\), where
\[
 f_1=e_0,\qquad f_2=(5e_0+3e_1)/4,\qquad f_3=(5e_0+3e_2)/4 .
\]
Take their opposite vertices to be
\[
 a=(5e_0+3e_3)/4,\qquad
 b_\theta=\bigl(5e_0+3\cos\theta\,e_3+3\sin\theta\,e_4\bigr)/4 .
\]
The vector \(b_\theta\) has positive time coordinate and
\(g(b_\theta,b_\theta)=(-25+9\cos^2\theta+9\sin^2\theta)/16=-1\).
The same calculation gives squared norm \(-1\) for
\(a,f_1,f_2,f_3\). The only edge pairings involving the
moving vertex are
\[
 (g(b_\theta,f_1),g(b_\theta,f_2),g(b_\theta,f_3))
              =(-5/4,-25/16,-25/16).
\]
Hence the two tetrahedra keep their metrics. Orient them so that
\([a,F]\) is negative and \([b_\theta,F]\) positive.

Here \(F^\perp=\operatorname{span}(e_3,e_4)\) and
\(\Delta(F,e_3,e_4)=1\cdot(3/4)^2=9/16=h_F\). Thus \(u=e_3\),
\(Ju=e_4\) and \(v=\cos\theta\,e_3+\sin\theta\,e_4\).
With \(t=\tan(\theta/2)\), equation \eqref{eq:samephase} gives
\[
 \cos\theta+\ii\sin\theta
  =\frac{1-t^2+2\ii t}{1+t^2}
  =\frac{(1+\ii t)^2}{(1+\ii t)(1-\ii t)}.
\]
After cancellation the numerator and denominator have distinct
simple roots. Thus
\begin{equation}
 q_F(t)=\frac{1+\ii t}{1-\ii t},\qquad
 \ord_{\ii}q_F=1,\qquad \ord_{-\ii}q_F=-1 .
 \label{eq:hingephase}
\end{equation}
Since \(q_F(\infty)=-1\), its entire divisor is
\([\ii]-[-\ii]\). The paths at these two places run from \(L_F(0)\)
to \(L_F(1)\) and \(L_F(-1)\), respectively. Orient both lattice edges
by increasing \(j\). With \(e_\pm=(e_3\pm\ii e_4)/\sqrt2\) one has
\(\ii\Delta(F,e_+,e_-)=9/16\). The products
\(c_{eF}B_e(\bar F)/h_F\) are \(+1\) and \(-1\), giving signed
contributions \(+a_F\) and \(-a_F\) at the respective places.
The substitution \(t=2z/(1-z^2)\) shows how ramification changes
the length of the path. On the real arc we restrict to a
neighborhood of \(z=0\). On the projective \(z\)-line we have
\[
 q_F(t(z))=\left(\frac{1+\ii z}{1-\ii z}\right)^2,\qquad
 \ord_{z=\ii}q_F(t(z))=2,\qquad \ord_{z=-\ii}q_F(t(z))=-2 .
\]
At \(z=\ii\) the lattice path traverses \(0,1,2\), and the
two distinct crossings contribute \(+a_F\) each.

\begin{figure}[htbp]
\centering
\begin{tikzpicture}[x=36mm,y=36mm,baseline=(current bounding box.center)]
  \coordinate (v0) at (0,0);
  \coordinate (v1) at (.6,0);
  \coordinate (v2) at (0,.6);
  \coordinate (v3) at ({10/51},{10/51});
  \draw[thick] (v0)--(v1)--(v2)--cycle;
  \draw (v0)--(v3)--(v1) (v3)--(v2);
  \foreach \v in {v0,v1,v2,v3} {\fill (\v) circle (1.25pt);}
  \node[below left] at (v0) {\(r_0\)};
  \node[below right] at (v1) {\(r_1\)};
  \node[above] at (v2) {\(r_2\)};
  \node[right=1pt] at (v3) {\(r_3\)};
\end{tikzpicture}
\qquad
\(\displaystyle a_{123}+a_{023}+a_{013}-a_{012}=0\)
\caption{The four base triangles in the Klein model of \(\HH^2\).
The three inner triangles partition the outer one and have the
opposite orientation to it.}
\label{fig:area}
\end{figure}
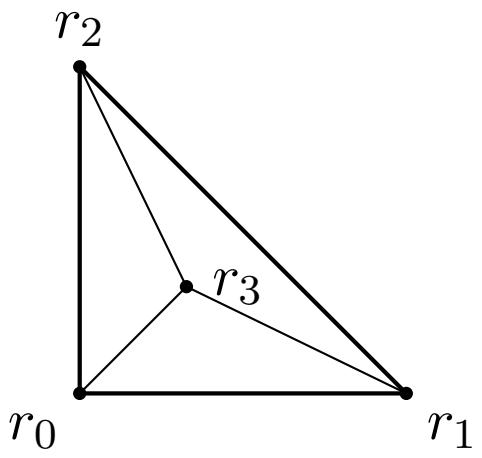

The zero and pole of a single phase lie at different points.
To see the cancellation at one point required by
\eqref{eq:pointwise}, we now close the hinge. Put
\(r_0=f_1,\ r_1=f_2,\ r_2=f_3\) and
\(r_3=(51e_0+10e_1+10e_2)/49\). The last vector has squared norm
\((-51^2+10^2+10^2)/49^2=-1\).
In the Klein chart the vertices \(r_0,r_1,r_2\) have spatial
coordinates \((0,0),(3/5,0),(0,3/5)\). The barycentric weights of
\(r_3\) are \((53,50,50)/153\), all positive, giving spatial
coordinates \((10/51,10/51)\). The three inner triangles in
Figure~\ref{fig:area} therefore partition the outer triangle.

Let \(S=\partial[r_0,r_1,r_2,r_3]\) be the boundary of the
abstract tetrahedron. Suspend \(S\) from \(a,b_\theta\).
Its oriented chain \(b_\theta*S-a*S\) has boundary
\[
 (S-b_\theta*\partial S)-(S-a*\partial S)=0 .
\]
Write \(D_{ijk}\) for the determinant of the columns \(r_i,r_j,r_k\)
in the basis \(e_0,e_1,e_2\), in increasing index order, and
\(s_{ijk}\) for the coefficient of \([r_i,r_j,r_k]\) in \(S\).
Expanding the determinants gives
\[
 \begin{array}{c|rrrr}
 ijk &123&023&013&012\\ \hline
 D_{ijk} &159/784&-15/98&15/98&9/16\\
 s_{ijk} &+1&-1&+1&-1\\
 \epsilon_F=\operatorname{sgn}(s_{ijk}D_{ijk})&+1&+1&+1&-1
 \end{array}
\]
For instance \(D_{123}=(51\cdot9-2\cdot5\cdot3\cdot10)/
(49\cdot16)=159/784\). The four determinants are nonzero,
so the base triangles are nondegenerate. Since each apex has
a nonzero component in \(\operatorname{span}(e_3,e_4)\), all
eight tetrahedra are nondegenerate as well. The four at \(a\)
are fixed, and the four at \(b_\theta\) rotate as a unit in the
\(e_3,e_4\)-plane, fixing the base plane pointwise. Thus only
the dihedral phases along the base triangles can change.
The flex is nontrivial because the pairing of the two nonadjacent
vertices \(g(a,b_\theta)=(-25+9\cos\theta)/16\) varies with
\(\theta\).

Order each base triangle as in \(S\), using Lemma~\ref{lem:sign}.
Its determinant in that order has sign \(\epsilon_F\), so
\(J_F e_3=\epsilon_F e_4\) and \(q_F=q^{\epsilon_F}\), with
\(q=(1+\ii t)/(1-\ii t)\). Each vertex matrix in the table is
invertible over \(\OO\) since its determinant is a nonzero
constant. Thus each \(M_F\) is the same lattice
\(M=\OO e_0+\OO e_1+\OO e_2\). Write
\(w_\pm=(e_3\pm\ii e_4)/\sqrt2\). For \(\epsilon_F=-1\),
the two null lines exchange roles in \eqref{eq:latticepath},
as do the factors \(q,q^{-1}\). In both cases the endpoint
lattices are
\[
 L_{\rm fixed}=M\perp(\OO w_++\OO w_-),\qquad
 L_{\rm moving}=M\perp(\OO q^{-1}w_++\OO qw_-).
\]
At each of \(t=\ii,-\ii\) the endpoints are adjacent by
\eqref{eq:hingephase}. Orient their common edge from fixed to
moving. With the orders in \(S\), all four paths have that
direction and \(c_{eF}=1\), so \(Z_e=S\) at both places. The
orders of the phases are \(\epsilon_F\) at \(\ii\) and
\(-\epsilon_F\) at \(-\ii\). Thus the left side of
\eqref{eq:placeidentity} at \(\ii\) is
\(a_{123}+a_{023}+a_{013}-a_{012}=0\) by the partition in
Figure~\ref{fig:area}. At \(-\ii\) the four areas occur with
opposite weights.

The partition also gives the volume directly. As integration
currents, the three inner triangles with their induced orientations
sum to the outer triangle with the opposite of its orientation
in \(S\). Thus \(S\) integrates every smooth two-form to zero.
Coning the same subdivision from either apex partitions the
outer tetrahedron with the corresponding orientations. The
suspended chain therefore integrates every smooth three-form to
zero at every time. Taking a primitive of the ambient volume
form gives \(V=0\).

\section{A four-dimensional cross-polytope of the simplest type}\label{app:cross}
The eight terms of \eqref{eq:crossarea} come from a single
lattice edge. To identify its real hyperbolic plane, we reduce
Gaifullin's vertex coordinates
\cite[\S3, (3.1)--(3.2), preprint (1)--(2)]{cross} at the
corresponding point. For rational Gram data we also compute
the eight terms separately when \(k=2\).

\emph{The coordinates.}
In a real space of signature \((4,1)\), take unit spacelike vectors
\(n_1,\ldots,n_4\) with nonsingular Gram matrix \(G=(g_{ij})\) of
signature \((3,1)\) and a perpendicular spacelike unit vector \(m\).
Let \(c_i\) be dual to the \(n_i\) in their span, so
\(g(c_i,n_j)=\delta_{ij}\). With the positive distinct parameters
of \eqref{eq:crossphase}, set
\[
 h_{ii}=1,\qquad
 h_{ij}=\frac{2\lambda_i(\lambda_i g_{ij}-\lambda_j)}
                     {\lambda_i^2-\lambda_j^2}\quad(i\ne j),
 \qquad D_i=\sum_{l=1}^4h_{il}c_l .
\]
Write \(t_i=\lambda_i u\), \(x_i=-2t_i^2/(1+t_i^2)\), and
\(y_i=2t_i/(1+t_i^2)\). The vertex vectors are
\begin{equation}
 \begin{aligned}
 d_i(u)&=D_i+x_i n_i+y_i m,\\
 a_i&=\frac{s_i c_i}{\sqrt{-g(c_i,c_i)}},&
 b_i(u)&=\frac{s'_i d_i(u)}{\sqrt{-g(D_i,D_i)}}.
 \end{aligned}
 \label{eq:crosscoords}
\end{equation}
We choose the data with \(c_i,D_i\) timelike and take the signs
\(s_i,s'_i\) that give future unit representatives at \(u=0\).
Since \(g(D_i,n_i)=1\), the vector \(D_i-n_i\) is orthogonal
to both \(n_i\) and \(m\). The component of \(d_i(u)\)
in their plane has squared length \((1+x_i)^2+y_i^2=1\).
Consequently \(g(d_i(u),d_i(u))=g(D_i,D_i)\) and the denominator
is constant. All coordinates are rational in \(u\), so the field
of Section~\ref{sec:arcs}, which contains \(u\), is \(\CC(u)\).

For \(i\ne j\), \(g(c_i,d_j)=g(c_i,D_j)\). Expanding the other
moving edge product gives
\[
 g(d_i,d_j)-g(D_i,D_j)
   =x_i h_{ji}+x_j h_{ij}+x_ix_j g_{ij}+y_i y_j=0 .
\]
Indeed, after multiplication by \((1+t_i^2)(1+t_j^2)\), the
coefficients of \(u^2\) and \(u^4\) vanish by
\(\lambda_i^2h_{ji}+\lambda_j^2h_{ij}=2\lambda_i\lambda_j\)
and \(h_{ji}+h_{ij}=2g_{ij}\), respectively. Both identities
follow from the formula for \(h_{ij}\). Thus all facet Gram
matrices are fixed. The nonedge product \(g(c_i,d_i)=g(c_i,D_i)+x_i\)
varies with \(u\).

\emph{The lattice edge and its plane.}
Fix \(p_k=\ii/\lambda_k\) with local parameter \(s=u-p_k\).
Assume that all facets are nondegenerate, as we verify below for
our examples. The opposite vertices \(a_k,b_k\) divide the
facets into two families.

Every facet containing \(a_k\) omits \(b_k\), so its vertices
are integral at \(p_k\). Its unit normal is also integral by
the cofactor formula of Section~\ref{sec:paths}, since the
denominator \(\sqrt{-\det G_\sigma}\) is a positive constant.
The determinant of the extended list is a unit because its
square is the negative of the extended Gram determinant. Thus
all these facets give the coordinate lattice \(L=\OO^5\).

The eight facets containing \(b_k\) are connected by changes of
one other vertex. At each change the shared ridge contains \(b_k\),
so the missing pair differs from \(k\). Its phase is a unit at
\(p_k\) by \eqref{eq:crossphase}. Hence the two facet lattices
coincide by \eqref{eq:latticepath}, and we may denote the common
lattice of this family by \(L'\).

The eight ridges missing \(k\) have orders of absolute value one.
All eight therefore cross the edge \(e=(L,L')\). Order each
ridge so that the facet with \(a_k\) has incidence \(-1\) and
the facet with \(b_k\) has incidence \(+1\). Every path now runs
from \(L\) to \(L'\), so \(c_{eF}=1\) throughout. We obtain
the oriented equatorial octahedral surface \(Z_e\) on the three
remaining pairs, with \(B_e(\bar F)/h_F=\epsilon_{I,J}\)
by \eqref{eq:crosssign}.

We can read off the quotient plane from the pole of \(b_k\).
At \(p_k\) the numerator of \(x_kn_k+y_km\) in
\eqref{eq:crosscoords} is \(2(n_k+\ii m)\), so the leading
coefficient spans \(\ell=\CC(n_k+\ii m)\). As \(b_k\in L'\),
the nonzero reduction of \(s b_k\) spans \(I_e=(sL'+sL)/sL\).
Put \(W=\{n_k,m\}^\perp_\RR\).
In the complexification of the positive plane spanned by \(n_k,m\),
the orthogonal complement of \(\ell\) is \(\ell\) itself. Hence
\(\ell^\perp=W_\CC\oplus\ell\), and \(U_e=\ell^\perp/\ell\)
identifies isometrically with \(W_\CC=W\otimes_\RR\CC\). The
real space \(W\) has signature \((2,1)\).

For \(j\ne k\) the vector \(c_j\) already lies in \(W\). Put
\[
 r_{jk}=\frac{2\lambda_j\lambda_k}{\lambda_k^2-\lambda_j^2},
 \qquad \xi_{jk}=D_j+\frac{2\lambda_j^2}{\lambda_k^2-\lambda_j^2}n_j.
\]
Direct substitution gives
\[
 g(\xi_{jk},n_k)
    =h_{jk}+\frac{2\lambda_j^2 g_{jk}}{\lambda_k^2-\lambda_j^2}
    =r_{jk},\qquad
 d_j(p_k)=(\xi_{jk}-r_{jk}n_k)+r_{jk}(n_k+\ii m).
\]
Thus the reduced normalized moving vertex has real representative
\(s'_j(\xi_{jk}-r_{jk}n_k)/\sqrt{-g(D_j,D_j)}\) in \(W\).
The three remaining fixed vertices are future unit vectors.
Each reduced \(b_j\) shares a triangle with a fixed vertex \(a_i\)
for \(i\ne j,k\), and their negative inner product is preserved.
All eight triangles therefore lie on the same sheet of \(\HH^2\)
in \(W\).

To determine the sign from the quotient, take \(w=n_k+\ii m\)
and \(f=(n_k-\ii m)/2\). Then \(g(w,f)=1\) and
\(\ii\Delta(z,w,f)=\Delta(z,n_k,m)\) for an ordered triple
\(z\) in \(W\). Write \(z_1,z_2,z_3\) for the three unit
representatives in increasing index order.

With this convention the facet containing \(a_k\) has
coefficient \((-1)^{|J|}\), since each replacement
\(a_j\mapsto b_j\) reverses the orientation across the shared
ridge. Deleting vertex \(k\) contributes \((-1)^{k-1}\).
To obtain incidence \(-1\), we must therefore use the order
for which
\begin{equation}
 B_e(\bar F)=(-1)^{|J|+k}\Delta(z_1,z_2,z_3,n_k,m).
 \label{eq:crossdet}
\end{equation}
For an exact sign calculation let \(M^{(k)}\) have rows and
columns indexed by \(S_k=[4]\setminus\{k\}\), with
\[
 M^{(k)}_{jl}=h_{jl}
       +\frac{2\lambda_j^2}{\lambda_k^2-\lambda_j^2}g_{jl}
       -r_{jk}g_{kl}.
\]
These are the \(c_l\)-coefficients of \(\xi_{jk}-r_{jk}n_k\), since
\(n_j=\sum_l g_{jl}c_l\). Its \(c_k\)-coefficient vanishes. The
exterior normal \(-\chi m\) gives
\[
 \Delta(a_1,-\chi m,a_2,a_3,a_4)
     =\chi\Delta(a_1,a_2,a_3,a_4,m)>0 .
\]
By \eqref{eq:crosscoords} and \(\prod_i s_i=\chi\), we obtain
\(\Delta(c_1,c_2,c_3,c_4,m)>0\).
Expand \eqref{eq:crossdet} along the fixed coordinate columns and
the \(c_k\)-entry \(g_{kk}=1\) of \(n_k\).
Moving \(k\) from last to its index position contributes
\((-1)^{4-k}\), and all length normalizations are positive. Thus
\[
 \operatorname{sgn}B_e(\bar F)
   =(-1)^{|J|}\!\prod_{i\in I}s_i\prod_{j\in J}s'_j\,
         \operatorname{sgn}\det M^{(k)}_{J,J},
 \qquad \det M^{(k)}_{\varnothing,\varnothing}=1 .
\]
For \(J=\varnothing\) this gives \(\prod_{i\ne k}s_i=\chi s_k\)
directly from the quotient.

At the conjugate point \(-p_k\) we again orient the edge from
the \(a_k\)-side to the \(b_k\)-side. All eight crossing coefficients
are still \(+1\), and the real representatives in \(W\) are
unchanged. The pole line is now spanned by \(n_k-\ii m\), so
\[
 \ii\Delta(z,n_k-\ii m,(n_k+\ii m)/2)=-\Delta(z,n_k,m).
\]
The determinant sign on each triangle reverses, just as its
phase order does.

\emph{An explicit choice of parameters.}
Take \(g_{ii}=1,\ g_{ij}=-4/11\) for \(i\ne j\), and
\(\lambda=(1,3,5,11)\). With \(\mathbf1=(1,1,1,1)^{\mathsf T}\),
\[
 G=\tfrac{15}{11}I-\tfrac4{11}\mathbf1\mathbf1^{\mathsf T},
 \qquad
 G^{-1}=\tfrac{11}{15}(I-4\mathbf1\mathbf1^{\mathsf T}).
\]
The eigenvalues of \(G\) are \(15/11\) on \(\mathbf1^\perp\) and
\(-1/11\) on \(\RR\mathbf1\). Its proper principal submatrices
are positive definite. In the \(c_i\) basis the form is \(G^{-1}\).
Take \(\sum c_i\) future, so \(g(c_j,\sum c_i)=-11\) and
\(g(c_j,c_j)=-11/5\). For the \(i\)-th row \(h_i\) of \(H=(h_{ij})\),
multiplication \(h_iG^{-1}h_i^{\mathsf T}\) gives, in order,
\[
 -\frac{78773}{4752},\qquad-\frac{17103}{1760},\qquad
 -\frac{14423}{42240},\qquad-\frac{312719}{11520}.
\]
Since \(g(D_i,\sum c_j)=-11\sum_jh_{ij}\), the future signs are
\(s=(+,+,+,+)\) and \(s'=(+,+,-,-)\). At \(u=0\) the four
vertices of the facet with moving labels \(J\) have determinant
\(\det H_{J,J}\) in the \(c_i\) basis before normalization and sign
choices. This follows by expanding along the fixed coordinate
columns. For \(|J|=0,1,2,3,4\), respectively, the minima of
\(\lvert\det H_{J,J}\rvert\) obtained from the displayed \(h_{ij}\) are
\[
 1,\quad 1,\quad \frac{169}{144},\quad
 \frac{229441}{69696},\quad \frac{82210489}{4460544}.
\]
They are all positive. Thus all sixteen facets are nondegenerate at
\(u=0\) and hence throughout the flex.

For \(k=2\) we have \(X_2=\{1,3,4\}\). Let \(A_J\) denote
the area of the triangle with vertices \(b_j\) for \(j\in J\)
and \(a_i\) for \(i\in\{1,3,4\}\setminus J\). We abbreviate
\(\{1,3\}\) to \(13\), and similarly for the other subsets.

\begin{samepage}
At \(p_2=\ii/3\) the two parities of \(|J|\) in \eqref{eq:crossarea} give
\begin{equation}
 A_\varnothing+A_{13}+A_{14}+A_{34}
       = A_1+A_3+A_4+A_{134}.
 \label{eq:eightareas}
\end{equation}
\begin{table}[H]
\caption{The eight unsigned triangular areas for \(\chi=1\) and
\(k=2\). Entries and totals are rounded separately to twelve
decimal places.}
\label{tab:eight}
\centering
\begin{tabular}{c r@{\qquad}c r}
\hline
\(J\)&\(A_J\;(\ord_{p_2}=+1)\)&\(J\)&\(A_J\;(\ord_{p_2}=-1)\)\\
\hline
\(\varnothing\)&\(0.253940409936\)&\(1\)&\(0.151586829222\)\\
\(13\)&\(0.312939045714\)&\(3\)&\(0.588925996417\)\\
\(14\)&\(0.060804583877\)&\(4\)&\(0.108595155636\)\\
\(34\)&\(0.478143142381\)&\(134\)&\(0.256719200634\)\\
\hline
Total&\(1.105827181909\)&Total&\(1.105827181909\)\\
\hline
\end{tabular}
\end{table}
\end{samepage}
The signs in Table~\ref{tab:eight} are the phase orders at
\(p_2\). We recover them from the quotient determinants in
\eqref{eq:crossdet}. For \(J=\{3\}\), the third moving vertex
before positive normalization has \(c_i\)-coordinates given by
\[
 s'_3(\xi_{32}-r_{32}n_2)
   =\tfrac{95}{132}c_1+\tfrac{247}{88}c_3-\tfrac{315}{176}c_4 .
\]
In this basis the determinant of
\(c_1,s'_3(\xi_{32}-r_{32}n_2),c_4,n_2\) is \(247/88\), since
\(n_2=\sum_i g_{2i}c_i\) and \(g_{22}=1\). All normalization
factors are positive, so \((-1)^{1+2}\) in \eqref{eq:crossdet}
gives a negative sign, as required by the pole of
\(q_{F_{\{1,4\},\{3\}}}\) at \(\ii/3\).

Since the facet Gram matrices are constant, we may compute
all areas at \(u=0\). For the three future unit columns
\(v_1,v_2,v_3\) of a face put \(C_{ij}=-g(v_i,v_j)\).
The hyperbolic cosine law and the angle defect in curvature
\(-1\) give
\[
 \cos\theta_i=\frac{C_{ij}C_{il}-C_{jl}}
                    {\sqrt{(C_{ij}^2-1)(C_{il}^2-1)}},
 \qquad
 A_J=\pi-\sum_{i=1}^3\theta_i,\qquad \{i,j,l\}=\{1,2,3\}.
\]
For \(k=1,3,4\) the sum of unsigned areas on each side of the
corresponding equality is \(1.204494658119\), \(0.689571326959\)
and \(1.418288066123\), respectively. The exact equalities at all
four places follow from \eqref{eq:crossarea} and, independently
for this family, from \cite[Theorem~7.6]{cross}.

\emph{A sign row with \(\chi=-1\).}
To see the effect of the common sign in \eqref{eq:crossphase},
keep the same \(\lambda\). Put
\(D=\operatorname{diag}(1,-1,1,1)\), replace \(G\) by
\(G^\ast=DGD\) and recompute \(h_{ij}\) from \(G^\ast\).
The proper principal minors are unchanged. With
\(c_1^\ast-c_2^\ast+c_3^\ast+c_4^\ast\) future, the same
Gram calculations give \(s=(+,-,+,+)\), \(s'=(+,+,+,-)\).
For the four squared norms \(g(D_i^\ast,D_i^\ast)\) and the
smallest absolute value of the sixteen facet minors we get
\[
 \left(-\frac{7493}{4752},-\frac{69631}{86240},
       -\frac{301303}{42240},-\frac{5298623}{564480}\right),
 \qquad \min_{J\subset[4]}|\det H^\ast_{J,J}|
       =\frac{2411809}{3415104}>0 .
\]
Again the vertices are finite and the facets nondegenerate.
At the base ridge missing \(k=1\), the exterior normal of \(T\)
is \(m\). The inward conormals at \(u=1/2\) are \(n_1\) and
\((3n_1+4m)/5\), so \(Jn_1=-m\) gives the phase \((3-4\ii)/5\).
The printed exponent \(s_1=1\) gives its reciprocal
\((3+4\ii)/5\). By \eqref{eq:crossphase} the order at \(p_1=\ii\)
is \(-1\).

For each set of rational Gram data we apply the principal-minor
formula to all \(4\cdot 2^3\) ridges. In every case we obtain
\(\operatorname{sgn} B_e(\bar F)=\chi s_k(-1)^{|J\cap X_k|}\).
The two phase conventions agree in Table~\ref{tab:eight}
because \(\chi=1\).

\section{The split ternary lattice}\label{app:ternary}

We justify the description of self-dual lattices by traceless
endomorphisms used in Lemma~\ref{lem:tree}.

\begin{lemma}\label{lem:split}
Let \(D=\CC((s))\), \(\OO=\CC[[s]]\), and let \(W\) be a ternary
quadratic space over \(D\) with a self-dual lattice. There is an
isometry from \(W\) to
\(W_0=(\mathfrak{sl}_2(D),\tfrac12\operatorname{tr}(XY))\).
In this model the self-dual lattices are the conjugates of
\(L_0=\mathfrak{sl}_2(\OO)\) by \(\operatorname{PGL}_2(D)\).
\end{lemma}
\begin{proof}
On \(W_0=\mathfrak{sl}_2(D)\) the form
\(\beta(X,Y)=\tfrac12\operatorname{tr}(XY)\) satisfies
\(\beta(X,X)=-\det X\). In the basis
\(H_0=\operatorname{diag}(1,-1),E_{12},E_{21}\) of \(L_0\)
the Gram matrix is
\[
 \begin{pmatrix}1&0&0\\0&0&1/2\\0&1/2&0\end{pmatrix}.
\]
The determinant \(-1/4\) is a unit. For any unimodular lattice
the reduced pairing is nondegenerate, hence by polarization in
characteristic zero some vector has nonzero squared norm.
Lift such a vector to \(v\) with \(g(v,v)\) a unit. The
projection \(x\mapsto g(x,v)v/g(v,v)\) splits off \(\OO v\)
orthogonally and leaves a unimodular complement. Induction gives
a diagonal Gram matrix with unit entries.

Every unit \(a\in\OO\) has a square root. After choosing a square
root of the constant term, we determine the coefficients of \(b\)
successively from \(b^2=a\), dividing at each step by \(2b(0)\).
Rescaling the basis thus makes every diagonal entry one. The
same argument applies to \(L_0\), so each self-dual lattice
in \(W\) is isometric to \(L_0\). Extending an isometry of
lattices to their \(D\)-spans identifies \(W\) with \(W_0\).

Any two self-dual lattices in this model are therefore isometric.
If the isometry has determinant \(-1\), precompose it with
\(-1\), which fixes the source lattice and has determinant
\(-1\) in dimension three. Thus \(\operatorname{SO}(W_0)(D)\)
acts transitively.

It remains to show that each special orthogonal transformation
comes from conjugation. For \(A\in\operatorname{GL}_2(D)\)
write \(C_A(X)=AXA^{-1}\). Invariance of trace gives
\(\beta(C_AX,C_AY)=\beta(X,Y)\).
On \(\operatorname{End}(D^2)\), left multiplication by \(A\)
acts on the two columns, and right multiplication by \(A^{-1}\)
acts on the two rows. Hence
\[
      \det(C_A\mid\operatorname{End}(D^2))
                 =(\det A)^2(\det A^{-1})^2=1 .
\]
The scalar summand is fixed pointwise, so \(C_A\) restricts to
a special orthogonal map on \(W_0\). A matrix commuting with
\(E_{12}\) and \(E_{21}\) is scalar. This gives an injection from
\(\operatorname{PGL}_2(D)\) into \(\operatorname{SO}(W_0)(D)\).

To prove surjectivity, take a nonzero traceless null matrix \(X\).
It has rank one and \(X^2=0\), so \(\ker X=\operatorname{im}X\). The kernel line
identifies the projective null conic with \(\mathbb P^1_D\),
with inverse \([u:v]\mapsto[(u,v)^{\mathsf T}(-v,u)]\).
Each special orthogonal transformation acts on this line by
some \(A\in\operatorname{PGL}_2(D)\), since the degrees of an
automorphism and its inverse multiply to one. Conjugation has
the same action on the conic, as \(\ker(C_AX)=A(\ker X)\).

Any four distinct \(D\)-points of the conic form a projective
frame, since a line meets it in at most two points. A projective
map fixing the first three is diagonal in that frame, and the
fourth forces the diagonal entries to agree. Our two linear
actions therefore differ by a scalar \(\lambda\). Orthogonality
and determinant one give \(\lambda^2=\lambda^3=1\), hence
\(\lambda=1\). This proves surjectivity and the conjugacy claim.
\end{proof}

\section*{Declarations}

\smallskip\noindent\textbf{Data availability}.
No datasets were generated or analysed in this theoretical study.

\smallskip\noindent\textbf{Conflicts of interest}.
The author declares no conflict of interest.

\smallskip\noindent\textbf{AI declaration}.
The author used ChatGPT to propose the proofs, make calculation and check the English writting.


\end{document}